\documentclass[11pt]{article}

\usepackage[margin=1in]{geometry}
\usepackage{amsmath,amssymb,amsthm,amsfonts}
\usepackage{mathtools}
\usepackage{bm}
\usepackage{booktabs}
\usepackage{algorithm}
\usepackage{algpseudocode}
\usepackage[hidelinks]{hyperref}
\usepackage{enumitem}
\usepackage{multirow}
\usepackage{graphicx}

\theoremstyle{plain}
\newtheorem{theorem}{Theorem}[section]
\newtheorem{proposition}[theorem]{Proposition}
\newtheorem{lemma}[theorem]{Lemma}
\newtheorem{corollary}[theorem]{Corollary}
\theoremstyle{definition}

\newtheorem{remark}[theorem]{Remark}
\newtheorem{assumption}[theorem]{Assumption}

\DeclareMathOperator{\spec}{spec}
\DeclareMathOperator{\dist}{dist}
\DeclareMathOperator{\rank}{rank}
\DeclareMathOperator{\spann}{span}

\newcommand{\R}{\mathbb{R}}
\newcommand{\Ltwo}{L^{2}(0,1)}
\newcommand{\norm}[1]{\lVert #1 \rVert}
\newcommand{\abs}[1]{\lvert #1 \rvert}

\title{A variable-projection physics-informed neural network\\
for the inverse Sturm--Liouville problem with two spectra%
\thanks{First submitted for publication on 10 November 2026.}}

\author{
Nikolaos Pallikarakis
\\[0.5em]
Mathematics Research Center, Academy of Athens,\\
11527 Athens, Greece\\
e-mail: npallikarakis@academyofathens.gr, ORCID:
\href{https://orcid.org/0000-0002-2385-6747}{0000-0002-2385-6747}
}

\date{}

\begin{document}
\maketitle

\begin{abstract}
We study the inverse problem of recovering the potential of a Sturm--Liouville
operator from finitely many eigenvalues associated with two families of
boundary conditions. As a baseline, we consider a supervised neural network
trained on simulated spectra. Our main approach is an unsupervised
variable-projection physics-informed neural network (VP-PINN). It represents
the potential in a cosine basis and the eigenfunctions by neural networks
satisfying the boundary conditions exactly. The method alternates two blocks,
the approximation of the eigenfunctions and the reconstruction of the
potential, which reduces to a linear least-squares problem. No eigenvalue
solver, damping or regularization parameter is required. We show that the
minimum of the network loss coincides with the squared spectral residual up to
the network approximation error. We derive the Jacobian of the reference
problem at zero potential in closed form, which determines the truncation
order. We also bound the reconstruction error in terms of the mismatch between
the truncated model and the spectral data. Numerical experiments examine the
truncation order, the conditioning, the number of eigenvalues and noise in the
data, with all reconstructions reported against an information ceiling.


\end{abstract}


\section{Introduction}
\label{sec:intro}

We consider the problem of recovering a real-valued function $q$ from finitely many
eigenvalues of the \emph{Sturm--Liouville} operator $-u''+qu$, computed for
two sets of boundary conditions. Computing those eigenvalues for a
known $q$ is the \emph{direct problem}, which is classical and can be solved
to high accuracy \cite{KNT2017AMC, LedouxMatslise2005}. Recovering $q$ from the knowledge of the spectrum is the \emph{inverse problem},
which is more difficult. A classical theorem of Borg states that two complete
spectra determine $q$, while one spectrum alone does not \cite{Borg1946}. A single spectrum suffices when $q$ is known in advance to be symmetric \cite{Hald1978}, and when $q$ is known on half of the interval
\cite{HochstadtLieberman1978}. In practice one has finitely many
eigenvalues, not infinite sequences, so uniqueness is lost and the
question becomes what can be recovered from the data, and how well.
Problems of this type arise across physics and engineering, for example in the recovery of stiffness or density profiles of a layered medium from vibrational
and spectral measurements \cite{Gladwell1986}. The Sturm--Liouville problem is the most thoroughly studied eigenvalue problem in mathematical physics, and it serves as the model on which numerical methods for more general eigenvalue problems are developed and tested.

Different computational methods are widely used for the numerical solution of
the inverse problem. The first represents $q$ in a finite-dimensional space,
discretises the operator by finite differences, finite elements or a boundary
value method, and solves the resulting nonlinear system iteratively, see
\cite{Andrew2017,IgnatievYurko2008} for surveys. The second converts the
spectra into data for a Gelfand--Levitan or transmutation kernel and iterates
on that instead \cite{KravchenkoBook2020,RundellSacks1992}. Both rely on a
spatial discretization, of an integral kernel or of the operator itself. A
third approach avoids iteration, reducing the problem directly to a
system of linear algebraic equations in the Neumann series of Bessel functions
representation \cite{KravchenkoTorba2021}.


Modern approaches apply machine learning to inverse problems,
exploiting the ability of neural networks (NN) to learn the nonlinear
relation between data and parameters \cite{ArridgeActa2019}. For the
present problem this means learning the inverse map directly from the eigenvalues. Spectra
can be simulated for a chosen family of potentials, and a map from
spectra to potentials is fitted to the resulting pairs
\cite{Lantz2021,PallikarakisML2024}. The reconstruction is then cheap
at inference. The fitting criterion constrains the map only at the
training inputs, however, so its behavior on a given spectrum
outside the training distribution is decided by the architecture
rather than by the physics.

A recent development is the class of \emph{physics-informed neural networks} (PINNs), in which physical relations such as the differential equation and the boundary conditions enter the learning procedure explicitly \cite{RaissiPINN2019}. Such networks have been applied to the direct eigenvalue problem 
for a known coefficient \cite{CornellQNM2022,JinQuantum2022,
ZhangZuZhang2024}. There the eigenvalue and the eigenfunction are
sought together, which implies various difficulties. Variable projection has been combined with networks for inverse parametric
PDEs, with measurements of the solution field \cite{DongWang2023}. To the best of our knowledge, the inverse Sturm--Liouville problem, and more
generally the inverse eigenvalue problem for a differential operator in which
the coefficient is unknown and only the spectrum is given, has not been treated
with the aid of PINNs.

The aim of this paper is to fill that gap. Two methods are developed
and compared. The supervised learning approach serves
as a baseline. The main
contribution is the variable-projection physics-informed method. The unknown potential is expanded in a finite-dimensional
space. The space is chosen as the cosine basis in which each given
eigenvalue responds to a single coefficient, and each eigenfunction
is represented by a neural network whose trial solution satisfies
the boundary conditions exactly. The computation alternates two
blocks. In the inner block, with the potential frozen, the networks solve a forward
eigenvalue problem to estimate the eigenfunctions. In the outer block, the networks are frozen and the potential is reconstructed from one linear least-squares solve, using the fact that the corresponding Rayleigh quotient
is exactly affine in the expansion coefficients. Thus, this update is
an inexact Gauss--Newton step for the nonlinear inverse problem, the
Jacobian being supplied by the squared eigenfunctions. No eigenvalue
solver or training set is used and the potential is recovered without any 
regularization. We call the method VP-PINN, where
VP stands for variable projection. 

The method is supported by a theoretical analysis. We show that the minimum of
the inner-block loss, as a function of the coefficients, coincides with the
squared spectral residual up to the network approximation error, which
justifies the alternation of the two blocks. We derive the Jacobian of the
reference problem at zero potential in closed form, providing a criterion for
selecting the truncation order, and we bound the reconstruction error
introduced by the projection step in terms of the mismatch between the
truncated model and the spectral data. We also introduce two
quantities for evaluating any reconstruction. The first is an
information ceiling, the best approximation of the true potential
that the truncation admits, so that reconstruction errors are
reported against a computable limit. The second is a spectral residual,
computed from the given eigenvalues alone, that measures how well a
candidate potential reproduces them.

The paper is organized as follows. Section~\ref{sec:setting}
introduces the setting, and Section~\ref{sec:theory} analyses what
a finite spectrum determines, which guides the variable-projection method that
follows. Sections~\ref{sec:datadriven} and~\ref{sec:method}
present the two approaches, the learned inverse map and the
VP-PINN method respectively, whose relation to
prior work is discussed in Section~\ref{sec:sota}.
Section~\ref{sec:results} includes the numerical results. We conclude and outline future work in Section~\ref{sec:summary}. To support reproducibility, we report the full architecture and training
settings, detailed dataset information, and comprehensive error analysis. 

\section{Setting and notation}
\label{sec:setting}

Let $q \in \Ltwo$ be a real valued function. As usual in the literature, $q$ denotes the
\emph{potential} function. We consider the Sturm--Liouville (or
one-dimensional stationary Schr\"odinger) eigenvalue problem
\begin{equation}
  -u''(x) + q(x)\,u(x) = \lambda\,u(x), \qquad x \in (0,1),
  \label{eq:expression}
\end{equation}
together with two sets of separated boundary conditions,
\begin{align}
  \text{(DD):}\quad & u(0)=0, \quad u(1)=0,          \label{eq:bcD}\\
  \text{(DN):}\quad & u(0)=0, \quad u'(1)=0.         \label{eq:bcN}
\end{align}
We call \eqref{eq:bcD} the \emph{Dirichlet--Dirichlet} family and
\eqref{eq:bcN} the \emph{Dirichlet--Neumann} family, and index them by
$\beta \in \{\mathrm{DD},\mathrm{DN}\}$. For each $\beta$ let $A_q^{\beta}$
denote the operator in $\Ltwo$ acting as $u\mapsto -u''+qu$ on the domain
\begin{equation}
  \mathcal{D}(A^{\mathrm{DD}}) = \{u\in H^{2}(0,1): u(0)=u(1)=0\},
  \qquad
  \mathcal{D}(A^{\mathrm{DN}}) = \{u\in H^{2}(0,1): u(0)=0,\ u'(1)=0\}.
\end{equation}
Each $A_q^{\beta}$ is self-adjoint, bounded below, and has compact resolvent,
so its spectrum is a sequence of simple real eigenvalues accumulating only at
$+\infty$ \cite{PoschelTrubowitz1987,Zettl2005}:
\begin{equation}
  \spec\bigl(A_q^{\beta}\bigr)
  = \{\lambda_1^{\beta}(q) < \lambda_2^{\beta}(q) < \cdots\}.
\end{equation}
We write $u_n^{\beta}(\cdot\,;q),\ n=1,2,\dots$ for the eigenfunctions, normalised in
$\Ltwo$. 

\paragraph{The reference (free) problem.} For $q\equiv 0$ the eigenpairs are explicit:
\begin{equation}
  \varphi_n^{\mathrm{DD}}(x)=\sqrt{2}\,\sin(n\pi x), \quad
  \mu_n^{\mathrm{DD}}=(n\pi)^2   \quad \text{and}
  \quad
  \varphi_n^{\mathrm{DN}}(x)=\sqrt{2}\,\sin\!\bigl((n-\tfrac12)\pi x\bigr), \quad
  \mu_n^{\mathrm{DN}}=\bigl((n-\tfrac12)\pi\bigr)^2 .
  \label{eq:free}
\end{equation}
These follow directly from \eqref{eq:expression} and the boundary conditions. They are used below as reference scales, as the
leading term of the neural representation (Section~\ref{ssec:inner}), and as an
initialiser (Section~\ref{ssec:optimisers}). 

\paragraph{Data.}
Fix integers $N_{\mathrm{DD}}, N_{\mathrm{DN}} \ge 1$ and set
$N := N_{\mathrm{DD}} + N_{\mathrm{DN}}$. The eigenvalues are the $N$ real numbers
\begin{equation}
  \Lambda^{\star}
  = \bigl(\lambda_1^{\mathrm{DD},\star},\dots,\lambda_{N_{\mathrm{DD}}}^{\mathrm{DD},\star},\,
          \lambda_1^{\mathrm{DN},\star},\dots,\lambda_{N_{\mathrm{DN}}}^{\mathrm{DN},\star}\bigr)
  \;\in\; \R^{N}.
  \label{eq:data}
\end{equation}
We use a global index $i \in \{1,\dots,N\}$ for the pairs $(\beta,n)$ in the
order displayed, and write $\varphi_i$, $\mu_i$, $u_i$ and $\lambda_i^{\star}$ 
accordingly. Throughout this work we take $N_{\mathrm{DD}}=N_{\mathrm{DN}}=N/2$.

\paragraph{The forward and inverse problems.}
Define
\begin{equation}
  \mathcal{F}: \Ltwo \longrightarrow \R^{N},
  \qquad
  \mathcal{F}(q) := \bigl(\lambda_i(q)\bigr)_{i=1}^{N}.
  \label{eq:forwardmap}
\end{equation}
Evaluating $\mathcal{F}$ is the direct eigenvalue problem,
solved to high accuracy, for instance, by
the piecewise-constant perturbation methods implemented in
\textsc{Matslise} \cite{LedouxMatslise2005} or by the Neumann series of Bessel functions
representation \cite{KNT2017AMC}. The inverse problem, and the subject of this
paper, is given a finite spectrum $\Lambda^{\star}$, to find the unknown potential $q$ with
$\mathcal{F}(q)=\Lambda^{\star}$. 

Throughout, $\norm{\cdot}_{L^2}$, $\norm{\cdot}_{L^\infty}$ and
$\norm{\cdot}_{H^2}$ denote norms of functions on $(0,1)$, and
$\norm{\cdot}_2$ the Euclidean norm of a vector.

\section{Information limits of a finite spectrum} 
\label{sec:theory}

This section presents the theory needed to justify the modelling choices of
Section~\ref{sec:method}. Some known results are stated and cited without
proof.

There are two main results. The first holds for every potential and shows that $N$
eigenvalues constrain $q$ along at most $N$ directions of $\Ltwo$, namely the
squared eigenfunctions, so the reconstruction is information limited. The second
concerns the Jacobian at the free potential $q=0$, which
can be written explicitly. There the directions that the data determine are spanned by cosines, and the matrix representing the data in
those coordinates is well conditioned. 

\subsection{Uniqueness}
\label{ssec:uniqueness}

One of the most celebrated results in inverse spectral theory is that a single spectrum does not determine $q$, but two do.

\begin{theorem}[\cite{Borg1946}]
\label{thm:borg}
Let $q,\tilde q \in L^{1}(0,1)$ be real valued. If
$\lambda_n^{\mathrm{DD}}(q)=\lambda_n^{\mathrm{DD}}(\tilde q)$ and
$\lambda_n^{\mathrm{DN}}(q)=\lambda_n^{\mathrm{DN}}(\tilde q)$ for all
$n \in \mathbb{N}$, then $q = \tilde q$ almost everywhere.
\end{theorem}

Theorem~\ref{thm:borg} concerns two complete spectra. With finitely many
eigenvalues uniqueness fails. The theorem also explains the choice
of \eqref{eq:bcD}--\eqref{eq:bcN}. One family alone is insufficient even in the infinite
limit unless $q$ is known in advance to be symmetric \cite{Hald1978}.

\subsection{The derivative of the eigenvalues}
\label{ssec:hf}

The key analytic tool required below is the derivative of an eigenvalue with
respect to the potential. This is a classical result, which we state in the
form given by \cite{PoschelTrubowitz1987} for the Dirichlet problem and by
\cite{KongZettl1996} for general separated boundary conditions. 

\begin{proposition}[{\cite{KongZettl1996,PoschelTrubowitz1987}}]
\label{prop:hf}
For each $i$ the map $q\mapsto\lambda_i(q)$ is continuously Fr\'echet differentiable on $\Ltwo$, and its Fr\'echet derivative is
\begin{equation}
  \bigl[\,\mathcal{F}'(q)h\,\bigr]_i
  \;=\;
  \int_0^1 h(x)\,u_i(x;q)^2\,dx,
  \qquad h \in \Ltwo,\quad i=1,\dots,N,
  \label{eq:hf}
\end{equation}
where $u_i(\cdot\,;q)$ is the $L^2$-normalized eigenfunction belonging to
$\lambda_i(q)$.
\end{proposition}

 Equation \eqref{eq:hf} says that the sensitivity of the $i$-th eigenvalue to a
local change of the potential is exactly the squared eigenfunction. The Jacobian
of $\mathcal{F}$ therefore has rows $u_1^2,\dots,u_N^2$, and no adjoint solve
and no finite differencing are needed to obtain it. The derivative of the given
data (the eigenvalues) with respect to the unknown (the potential) is
available in closed form from quantities (the eigenfunctions) the method
computes. As we show below, this is what the outer block of Section~\ref{ssec:outer}
uses to reduce the update of the potential to a single linear solve.

As an immediate consequence of
Proposition~\ref{prop:hf}, we have the following result. 

\begin{corollary}
\label{cor:rank}
$\rank \mathcal{F}'(q) \le N$ for every $q$, and the range of
$\mathcal{F}'(q)^{*}$ is $\spann\{u_1^2,\dots,u_N^2\}$.
\end{corollary}

\begin{proof}
Direct from \eqref{eq:hf}. $\mathcal{F}'(q)$ has $N$ rows, and its adjoint
maps $\R^{N}$ onto the span of those rows.
\end{proof}

A second result follows, as a property of the
\emph{Rayleigh quotient}
\begin{equation}
  \mathcal{R}(u,q)
  \;=\;
  \frac{\displaystyle\int_0^1\bigl(u'(x)^2+q(x)u(x)^2\bigr)\,dx}
       {\displaystyle\int_0^1u(x)^2\,dx}
  \label{eq:rayleigh}
\end{equation}
that makes the scheme practical.

We call a function \emph{admissible} if it lies in $H^{2}(0,1)$ and satisfies
the essential boundary conditions of its family, that is $v(0)=0$, together
with $v(1)=0$ in the (DD) case.

\begin{lemma}[\cite{CourantHilbert1953,Parlett1998}] 
\label{lem:stationarity}
Fix $q$, let $u_i$ be an $L^2$-normalised eigenfunction, and let $v$ be
admissible with $\norm{v}_{L^2}=1$ and
$\langle v,u_i\rangle_{L^2}\ge0$. If
$\norm{v-u_i}_{H^2}=\mathcal{O}(\varepsilon)$ then
$\mathcal{R}(v,q)-\lambda_i(q) = \mathcal{O}(\varepsilon^2)$.
\end{lemma}

Lemma~\ref{lem:stationarity} is the second-order accuracy of the Rayleigh quotient. It allows the outer block of
Section~\ref{ssec:outer} to work with approximate eigenfunctions,
since an $\mathcal{O}(\varepsilon)$ error in $u_i$ perturbs the
associated Rayleigh quotient only at $\mathcal{O}(\varepsilon^2)$.

Corollary~\ref{cor:rank} motivates the \emph{information
ceiling} \eqref{eq:ceiling} of Section~\ref{ssec:null}. The $N$ measured eigenvalues are sensitive to a perturbation only through the
span of the $N$ squared eigenfunctions, so recovering an unrestricted
 $q$ requires either truncation or prior information. The Jacobian $\mathcal{F}'(q)$ is not injective on
 $\Ltwo$, since its kernel, the set orthogonal to
 $u_1^{2},\dots,u_N^{2}$, is infinite-dimensional. 
The following two subsections make Corollary~\ref{cor:rank} explicit. Both work
at the free potential $q=0$, where the eigenfunctions are known in closed form
\eqref{eq:free}. 
\subsection{Cosine coordinates}
\label{ssec:cosines}
 
We first examine how a small potential shifts the eigenvalues. To first order
each eigenvalue depends on the mean of $q$ and on a single cosine coefficient,
which motivates expanding the unknown potential in the cosine system
\begin{equation}
  \phi_0 \equiv 1, \qquad \phi_k(x) = \cos(k\pi x)\ \ (k\ge1).
  \label{eq:cosbasis}
\end{equation}
This is complete and orthogonal in $\Ltwo$, with $\norm{\phi_0}_{L^2}^2=1$,
$\norm{\phi_k}_{L^2}^2=\tfrac12$ for $k\ge1$, and $\int_0^1\phi_k=0$ for $k\ge1$.
 
\begin{proposition}[First-order eigenvalue perturbation, cf.\
  \cite{LowePilantRundell1992}]
\label{prop:born}
Let $q = c_0+\sum_{k\ge1}c_k\phi_k$ in $\Ltwo$. Then, for each fixed $n$,
\begin{equation}
  \lambda_n^{\mathrm{DD}}(q)
  = \mu_n^{\mathrm{DD}}+c_0-\tfrac12c_{2n}
  +o\bigl(\norm{q}_{L^2}\bigr),
  \qquad
  \lambda_n^{\mathrm{DN}}(q)
  = \mu_n^{\mathrm{DN}}+c_0-\tfrac12c_{2n-1}
  +o\bigl(\norm{q}_{L^2}\bigr)
  \label{eq:born}
\end{equation}
as $\norm{q}_{L^2}\to0$.
\end{proposition}
 
\begin{proof}
By Proposition~\ref{prop:hf} the map $q\mapsto\lambda_n^\beta(q)$ is Fr\'echet differentiable on $\Ltwo$ with derivative \eqref{eq:hf}, so the first-order expansion about
$q=0$, where the eigenfunctions are the reference ones \eqref{eq:free}, gives
\begin{equation}
  \lambda_n^\beta(q)
  =
  \mu_n^\beta
  +
  \int_0^1 q(x)\bigl(\varphi_n^\beta(x)\bigr)^2\,dx
  +
 o\bigl(\norm{q}_{L^2}\bigr),
  \qquad \beta\in\{\mathrm{DD},\mathrm{DN}\}.
  \label{eq:born-start}
\end{equation}
For the (DD) family, \eqref{eq:free} and $2\sin^2\theta=1-\cos(2\theta)$
give
\begin{equation}
  \bigl(\varphi_n^{\mathrm{DD}}(x)\bigr)^2
  = 2\sin^2(n\pi x) = 1-\cos(2n\pi x) = \phi_0(x)-\phi_{2n}(x),
  \label{eq:squaresD}
\end{equation}
and similarly, for the (DN) family,
\begin{equation}
  \bigl(\varphi_n^{\mathrm{DN}}(x)\bigr)^2
  = 2\sin^2\!\bigl((n-\tfrac12)\pi x\bigr)
  = 1-\cos\!\bigl((2n-1)\pi x\bigr)
  = \phi_0(x)-\phi_{2n-1}(x).
  \label{eq:squaresN}
\end{equation}
It remains to evaluate the two resulting integrals. By orthogonality,
\[
  \int_0^1 q\,\phi_0 = c_0,
  \qquad
  \int_0^1 q\,\phi_m = \tfrac12 c_m \quad (m\ge1),
\]
so that
\[
  \int_0^1q\,\bigl(\varphi_n^{\mathrm{DD}}\bigr)^2 = c_0-\tfrac12c_{2n},
  \qquad
  \int_0^1q\,\bigl(\varphi_n^{\mathrm{DN}}\bigr)^2 = c_0-\tfrac12c_{2n-1}.
\]
Substitution into \eqref{eq:born-start} proves \eqref{eq:born}.
\end{proof}

The limit above is $\norm{q}_{L^2}\to0$ at fixed $n$. Proposition~\ref{prop:born} is used for the structure of its first-order term,
not for the size of the remainder. The family (DD) sees the even cosine
coefficients, the family (DN) the odd ones, and both the mean $c_0$. Each eigenvalue therefore responds to a single
coefficient, apart from the common dependence on $c_0$, and each family alone
probes only half of the indices. This is why two are needed. That the reference problem takes this Fourier--cosine form is classical, and
it is the reason a truncated trigonometric expansion of $q$ has long been the
standard parameterisation for finite spectral data
\cite{HaldRR1978,LowePilantRundell1992,RundellSacks1992}. We adopt that parameterisation here. It also explains the symmetric exception to Theorem~\ref{thm:borg}: if $q(x)=q(1-x)$ then $\phi_k(1-x)=(-1)^k\phi_k(x)$, so only even coefficients survive, and these are exactly the ones the family (DD) sees.

For $q\ne0$ the rows of the Jacobian are the squared
eigenfunctions of Proposition~\ref{prop:hf} rather than the reference ones,
but the cosine system remains complete in $\Ltwo$. 
The analysis at the reference potential serves
throughout as a guide. It is the case in which the Jacobian is available in closed form, computed
exactly from \eqref{eq:hf}, and
its rank conclusions hold at every potential by Corollary~\ref{cor:rank}.
 
\subsection{The reference-potential Jacobian}
\label{ssec:null}
 
Let $V_K:=\operatorname{span}\{\phi_0,\ldots,\phi_K\}$. When solving the inverse problem, the reconstruction is restricted to $V_K$, so every candidate potential has the form
\begin{equation}
  q_{\bm c}(x)=\sum_{k=0}^{K}c_k\phi_k(x),
  \qquad
  \bm c=(c_0,\ldots,c_K)^\top\in\R^{K+1}.
  \label{eq:qc}
\end{equation}
We denote by $q^\dagger$ the true potential and by $q_K^\dagger$ its
$L^2$-orthogonal projection onto $V_K$. Since the cosine functions are
orthogonal, that projection has coefficients
$c_k^\dagger=\langle q^\dagger,\phi_k\rangle_{L^2}/\norm{\phi_k}_{L^2}^2$, and
using $\norm{\phi_0}_{L^2}^2=1$ and $\norm{\phi_k}_{L^2}^2=\tfrac12$ for
$k\ge1$,
\begin{equation}
  c_0^\dagger=\int_0^1q^\dagger(x)\,dx,
  \qquad
  c_k^\dagger=2\int_0^1q^\dagger(x)\phi_k(x)\,dx .
  \label{eq:ctrue}
\end{equation}
By Parseval's identity, the norm of this approximation error is the norm
of the tail of the cosine series of the true potential, which we call  \emph{information ceiling}
\begin{equation}
  \varepsilon_{\mathrm{ceil}}
  \;=\; \norm{q^{\dagger}-q_K^\dagger}_{L^2}
  \;=\; \Bigl(\tfrac12\textstyle\sum_{k>K}(c_k^{\dagger})^2\Bigr)^{1/2}.
  \label{eq:ceiling}
\end{equation}
Both the reference coefficients $\bm c^{\dagger}$ and the quantity
$\varepsilon_{\mathrm{ceil}}$ require no computation beyond \eqref{eq:ctrue}.

We now study the map from the potential to the finite set of
eigenvalues, i.e. the Fr\'echet derivative of $\mathcal{F}$ evaluated at the free potential $q=0$. Let $J_0 \in \R^{N\times(K+1)}$ denote the Jacobian of
$\bm c \mapsto \mathcal{F}(q_{\bm c})$ evaluated at $\bm c = 0$. By
\eqref{eq:hf}, \eqref{eq:squaresD} and \eqref{eq:squaresN},
\begin{equation}
  (J_0)_{ik}
  = \bigl[\,\mathcal{F}'(0)\phi_k\,\bigr]_i
  = \int_0^1 \varphi_i^2\,\phi_k
  \;=\;
  \begin{cases}
    1, & k=0,\\[2pt]
    -\tfrac12, & k=m(i)\le K,\\[2pt]
    0, & \text{otherwise},
  \end{cases}
  \label{eq:J0}
\end{equation}
where $m(i)$ is the cosine-mode index associated with eigenvalue $i$,
\[
  m(i)=
  \begin{cases}
    2n, & \text{if } i \text{ denotes } \lambda_n^{\mathrm{DD}},\\
    2n-1, & \text{if } i \text{ denotes } \lambda_n^{\mathrm{DN}}.
  \end{cases}
\]
Since $N_{\mathrm{DD}}=N_{\mathrm{DN}}=N/2$ the map $i\mapsto m(i)$ is a bijection
from the $N$ measurements onto $\{1,\ldots,N\}$. 
For illustration, the matrix at $K=N-2$ has the form
\begin{equation}
J_0=\begin{pmatrix}
1&0&-\frac12&0&\cdot&0&\cdot&0&\cdot\\[-1pt]
1&\cdot&0&0&-\frac12&\cdot&0&\cdot&0\\[-1pt]
\vdots&&&\ddots&&&\ddots&\\[-1pt]
1&\cdot&\cdot&\cdot&\cdot&0&\cdot&0&-\tfrac12\\
1&0&\cdot&\cdot&\cdot&\cdot&\cdot&\cdot&0\\
1&-\frac12&0&\cdot&\cdot&\cdot&\cdot&\cdot&\cdot\\
1&0&0&-\frac12&\cdot&\cdot&\cdot&\cdot&\cdot\\[-1pt]
\vdots&&&\ddots&&&\ddots&\\
1&0&\cdot&\cdot&\cdot&0&\cdot&-\frac12&0\\
1&0&\cdot&\cdot&\cdot&\cdot&\cdot&\cdot&0
\end{pmatrix},
\label{eq:J0N2}
\end{equation}
with the rows ordered as $\lambda_1^{\mathrm{DD}},\dots,\lambda_{N/2}^{\mathrm{DD}},
\lambda_1^{\mathrm{DN}},\dots,\lambda_{N/2}^{\mathrm{DN}}$ and the columns as
 $c_0,\dots,c_{N-2}$. Each matched row carries the entry $-\tfrac12$ in its own
column $m(i)\le K$. The last row of each family, whose modes $N$ and $N-1$ exceed $K$, reduces to $e_0^{\top}$, the first coordinate vector of $\R^{K+1}$. 
 
\begin{proposition}[Singular values and kernel at $K=N$]
\label{prop:svd}
Let $K=N$. The singular values of $J_0$
are
\begin{equation}
  \sigma_1 = \sqrt{N+\tfrac14}\ \ \text{(simple)},
  \qquad
  \sigma_2=\dots=\sigma_N = \tfrac12 ,
  \label{eq:sigmas}
\end{equation}
so $\rank J_0 = N$ and the condition number of $J_0$, defined as the
ratio of the largest to the smallest nonzero singular value, is
\begin{equation}
  \kappa_2(J_0) \;=\; \sigma_1/\sigma_N \;=\; \sqrt{4N+1},
  \label{eq:cond}
\end{equation}
and $\ker J_0 = \spann\{\bm v\}$ with $\bm v = (1,2,2,\dots,2)^{\!\top}$.
\end{proposition}
 
\begin{proof}
Write $J_0 = \bm 1 e_0^{\!\top} - \tfrac12 P$, where $\bm 1\in\R^{N}$ is the
vector of ones and 
$P\in\R^{N\times(K+1)}$ has $P_{i,m(i)}=1$ and zeros elsewhere. Since $m$ is a
bijection onto $\{1,\dots,N\}$ and $m(i)\neq0$, the rows of $P$ are distinct
coordinate vectors other than $e_0$, so $PP^{\!\top}=I_N$ and $Pe_0=0$. Hence
\[
  J_0 J_0^{\!\top}
  = \bm 1 (e_0^{\!\top}e_0) \bm 1^{\!\top}
    - \tfrac12\bm 1 (Pe_0)^{\!\top}
    - \tfrac12 (Pe_0)\bm 1^{\!\top}
    + \tfrac14 PP^{\!\top}
  = \bm 1\bm 1^{\!\top} + \tfrac14 I_N .
\]
Since the singular values of $J_0$ are the square roots of the eigenvalues of
$J_0J_0^{\!\top}$, it suffices to find the eigenvalues of this $N\times N$
matrix. The eigenvalues of $\bm 1\bm 1^{\!\top}$ are $N$, with eigenvector $\bm 1$, and
$0$ with multiplicity $N-1$. Adding $\tfrac14 I_N$ shifts them to $N+\tfrac14$
and $\tfrac14$, and taking square roots gives \eqref{eq:sigmas} and
\eqref{eq:cond}. For the kernel, the $i$-th entry of $J_0\bm v$ is $v_0-\tfrac12 v_{m(i)}=1-1=0$
for every $i$. Since $\rank J_0=N$ and $J_0$ has $N+1$ columns,
$\dim\ker J_0=1$, so $\ker J_0=\spann\{\bm v\}$.
\end{proof}

Closed-form computations of related Jacobians appear in the literature. In
\cite{LowePilantRundell1992} the same Fourier basis is used for the shooting
functional rather than the eigenvalue map, with a condition number growing
like $N^{2}/2$. In \cite{AcetoGhelardoniMagherini2012} the eigenvalue map is
used in the square case, with the Jacobian entries of \cite{Rohrl2005}, where the matrix is nonsingular and no kernel arises. It is shown that its
condition number can be computed analytically and grows linearly in $N$, see
also \cite{GaoBVM2014}. Proposition~\ref{prop:svd} treats $K=N$, where the parameterisation carries one
degree of freedom more than the data and a kernel appears.
 
The kernel corresponds to an explicit function. Substituting $\bm v=(1,2,2,\dots,2)^{\!\top}$ into
\eqref{eq:qc} gives,
\begin{equation}
  q_{\bm v}(x) \;=\; 1 + 2\sum_{k=1}^{N}\cos(k\pi x)
  \;=\; \frac{\sin\bigl((N+\tfrac12)\pi x\bigr)}{\sin(\pi x/2)},
  \label{eq:dirichletkernel}
\end{equation}
which is a Dirichlet kernel, of height $2N+1$ at $x=0$ and $\mathcal{O}(1)$ elsewhere.
At $K=N$, adding any multiple of $q_{\bm v}$ to a candidate potential leaves every eigenvalue unchanged as far as the reference Jacobian is concerned, while producing a spike at the left endpoint.
 
\begin{remark}
\label{rem:asym}
Since the cosines integrate to zero, $\int_0^1q_{\bm v}=1\neq0$, so at $K=N$ the mean of the potential is among the quantities that the reference
Jacobian $J_0$ leaves undetermined. The mean is nevertheless available from
the asymptotics, since the eigenvalues of a regular Sturm--Liouville problem
satisfy $\lambda_n=\mu_n+\bar q+o(1)$ as $n\to\infty$, with
 $\bar q=\int_0^1q$, for any $q\in L^{1}(0,1)$ \cite{PoschelTrubowitz1987,Zettl2005}. This estimate is used in
\cite{RundellSacks1992}, where for two-spectrum data the values from the two
families are averaged, and we use it in the same way to initialise $c_0$ (Section~\ref{ssec:optimisers}).
\end{remark}

The next proposition shows that the
kernel itself disappears as soon as $K\le N-1$.
 
\begin{proposition}[Truncation below the rank]
\label{pr:square}
Let $K\le N-1$. Then $J_0$ has full column rank $K+1$. In particular
$\ker J_0=\{0\}$, and the least-squares solution of $J_0\bm c=\bm d$ is unique.
\end{proposition}

\begin{proof}
Let $S=\{i:m(i)>K\}$ be the set of eigenvalues whose cosine index the
truncated model does not carry. Since $m$ is a bijection onto $\{1,\dots,N\}$
and $K\le N-1$, we have $\abs{S}=N-K\ge1$, and $m$ maps the complement of $S$
bijectively onto $\{1,\dots,K\}$. By \eqref{eq:J0} row $i$ of $J_0$ is
$e_0^{\!\top}$ when $i\in S$, the column indexed $m(i)$ being absent, and
$e_0^{\!\top}-\tfrac12e_{m(i)}^{\!\top}$ otherwise.

Suppose $J_0\bm c=\bm 0$. Taking any $i\in S$, the $i$-th entry is $c_0$, so
$c_0=0$. Taking $i\notin S$, the $i$-th entry is $c_0-\tfrac12c_{m(i)}$, so
$c_{m(i)}=0$, and as $i$ runs over the complement of $S$, the index $m(i)$ runs
over all of $\{1,\dots,K\}$. Hence $c_k=0$ for every $k$, so $\ker J_0=\{0\}$
and $J_0$ has full column rank.
\end{proof}

\textbf{Choice of $K$.} At $K=N$ the system is underdetermined and by
\eqref{eq:dirichletkernel} the shifts can be fitted while adding an
arbitrary multiple of a function that spikes at the left endpoint, so
this truncation is excluded. For every $K\le N-1$ the coefficient
vector is uniquely determined by the least-squares problem, as shown above. At $K=N-1$ the system is square, so the
data are fitted exactly. As we show below, this exact fit shifts the
coefficients, since the truncated model cannot represent
 $q^{\dagger}$. At $K\le N-2$ the system is over-determined. The
eigenvalues with $m(i)>K$ have identical rows in $J_0$ (see matrix \eqref{eq:J0N2}), so their
shifts cannot be fitted independently, and part of the mismatch stays
in the residual. We adopt the largest over-determined truncation,
 $K=N-2$. Viewed as a map $\R^{K+1}\to\R^{N}$, $J_0$ is surjective but not
injective at $K=N$, bijective at $K=N-1$, and injective but not
surjective at $K\le N-2$. The adopted truncation prefers a failure of
surjectivity, which limits the fit, to a failure of injectivity,
which would leave the coefficients undetermined. Section~\ref{ssec:truncation} quantifies these effects, and
Section~\ref{ssec:Kablation} provides the numerical test between the
two truncations.

Since the data constrain only $N$ directions, an algorithm cannot
recover more from the given data alone. That a finite spectrum
determines the low-frequency modes of $q$ is standard. It is stated in
\cite{LowePilantRundell1992}, observed in \cite{JiangLiXu2021}, and
\cite{RundellSacks1992} compares reconstructions directly against
truncated Fourier partial sums.

Equation \eqref{eq:ceiling} provides a direct way to compute the resulting error. Every reconstruction
error is therefore reported together with $\varepsilon_{\mathrm{ceil}}$ of \eqref{eq:ceiling}, and a method is judged by its distance to that
quantity rather than to $q^{\dagger}$. It is a lower bound for every
reconstruction in $V_K$, since $q_K^{\dagger}$ is the orthogonal projection of
$q^{\dagger}$ onto $V_K$, but not a universal one. A supervised-learning method that assumes the correct
finite-parameter family in advance would beat it on a potential from
that family, but may fail on potentials outside it.
Sections~\ref{sec:datadriven} and~\ref{ssec:mlp} make that trade-off
precise.

\section{Method I: learning the inverse map from data} 
\label{sec:datadriven}

The alternative to solving the inverse problem is to learn it. One chooses a
family of potentials, solves the direct problem
for each to generate a large training dataset, and fits a map from spectra to potentials by minimising the errors between predictions and targets. This is the standard supervised route to a learned inverse
operator, see, e.g., the survey \cite{ArridgeActa2019}. Such an approach has been applied to inverse
spectral problems in \cite{Lantz2021, PallikarakisML2024, YinXuMengLiu2024}. We use it
in Section~\ref{sec:results} as a baseline, and to select the potentials
on which the physics-informed method is tested.

\subsection{The construction and its scope}
\label{ssec:range}

Fix a grid $0=x_1<\dots<x_M=1$ and discretise a potential with its vector of
samples in $\R^{M}$. Training potentials are drawn from parametric families. Solving the direct problem for each gives pairs
$\bigl(\Lambda^{(j)},\bm q^{(j)}\bigr)_{j=1}^{L}$ with
$\Lambda^{(j)}=\mathcal{F}(q^{(j)})$, and a map
$\mathcal{G}:\R^{N}\to\R^{M}$ is fitted by minimising
\begin{equation}
  \frac{1}{L}\sum_{j=1}^{L}
  \bigl\lVert \mathcal{G}\bigl(\Lambda^{(j)}\bigr)-\bm q^{(j)}\bigr\rVert_2^{2},
  \label{eq:erm}
\end{equation}
where $L$ is the number of samples. The reconstruction of a measured spectrum $\Lambda^{\star}$ is
$\mathcal{G}(\Lambda^{\star})$, at low cost, and this is the method's
main advantage.

What \eqref{eq:erm} determines is
illustrated by the experiments in Section~\ref{ssec:mlp}. The objective
evaluates the fitted map only at the finite set of training spectra
$\{\Lambda^{(j)}\}_{j=1}^{L}$. Consequently, it directly constrains
$\mathcal{G}$ only at these inputs, and imposes no direct condition on
$\mathcal{G}(\Lambda^{\star})$ when $\Lambda^{\star}$ is not one of the training spectra.

\subsection{Behaviour outside the training distribution}
\label{ssec:ood}

A measured spectrum $\Lambda^{\star}$ will not in general coincide with the training spectrum.  It may correspond to a potential outside the
training family or outside the parameter range represented in the data. At such
inputs, the prediction is determined by the learned extension of the map, and
there is no guarantee from \eqref{eq:erm} alone that this extension is accurate.
Its behaviour depends on the training distribution, the network architecture,
the optimiser, and other aspects of the fitting procedure. Adding more training samples imposes constraints at the new inputs, and usually improves the fitted map nearby, but it does not by itself determine its behaviour at
inputs that remain unsupported by the training set.

A network trained to approximate the inverse of the forward operator $\mathcal{F}$ under specific
physical conditions encodes an operator intrinsically tied to those
conditions \cite{ArridgeActa2019}, and cannot straightforwardly generalise to
inputs generated by a different physical regime. Since $\mathcal{F}$ in such a setting depends on the underlying parameters, each regime change alters the
operator and produces inputs the network was never shown. Under a
sufficiently severe distributional shift of this kind, trained networks have
been observed to lose sensitivity to their inputs
\cite{kang2024ocs}, and this is a documented limitation of
data-driven regression applied to physical systems \cite{lejeune2022ood}. In that terminology, the given data lie outside
the distribution of input space covered by the training data, and the fitted map is required to extrapolate rather than interpolate. In the experiments of Section~\ref{ssec:mlp} the shift is simpler since the operator and the boundary conditions are fixed and only the coefficient ranges of the potentials
change. This corresponds to a covariate shift in the network's input. 

Two features of the resulting behaviour are important for our analysis. First, it carries no internal warning. The map returns a potential, which might look plausible, whether or not the input resembles its training data. Second, it is nevertheless detectable from outside, by solving the direct   problem for the reconstruction and comparing with the given eigenvalues:
      \begin{equation}
        \eta(q) \;=\; \bigl\lVert \mathcal{F}(q) - \Lambda^{\star}\bigr\rVert_2 .
        \label{eq:eta}
      \end{equation}
This requires no knowledge of the true potential, and is the \emph{spectral residual}. It is what a practitioner with real measurements can always compute, provided that the direct problem can be solved for the candidate, i.e.,  $\mathcal{F}(q)$ can be evaluated. It is therefore a diagnostic of consistency with the provided spectrum, not a
guarantee  of uniqueness or of small error in the potential.

Retraining on coefficient ranges, or physical conditions, that cover the new
measured data can restore accuracy, as e.g.\ \cite{Mindrinos2025} reports and
as the experiments that follow would predict. What this
requires is knowing in advance to which region of parameter space, or to which
physical regime, the unknown potential belongs. Providing such information restricts the admissible class of potentials and hence acts as a prior. The physics-informed method of the next section requires no such knowledge because it uses no training set, so the present limitation does not apply to it. Its limitation is of a different kind, fixed by the input itself. That is the information ceiling
\eqref{eq:ceiling}, which as we observe below, shrinks as more eigenvalues
are used.

\section{Method II: the variable-projection physics-informed network}
\label{sec:method}

In the following, we present the methodology of the VP-PINN model. The method
alternates two blocks. In the \emph{inner} block, physics-informed networks
solve the direct problem for the eigenfunctions. In the \emph{outer} block, the
potential is reconstructed by a least-squares solve.

\subsection{Discretisation of the unknown potential}
\label{ssec:discretisation}

The unknown potential is represented as in \eqref{eq:qc}, by $K+1$ real
coefficients rather than by a network, in contrast with the eigenfunctions and
with the usual physics-informed treatment of an unknown coefficient
\cite{JiTikhonovPINN2025,RaissiPINN2019}. This choice is deliberate. Once $q$ is fixed, each
eigenfunction is determined by the differential equation, so a network has a
well-posed target and its many parameters are constrained pointwise. The
potential is determined only through the $N$ given eigenvalues, which by
Corollary~\ref{cor:rank} constrain at most $N$ directions of $q$ however it is
parameterised. A representation with substantially more freedom than that would leave
the unconstrained part to be fixed by the architecture and the optimiser rather
than by the physics. As we show below, it also keeps the dependence on the unknown
linear, which allows the update for $q$ to be a single linear solve. A network representation would be nonlinear in its
parameters and this separability would be lost.

Since every element of $V_K$ is a finite combination of the smooth functions
\eqref{eq:cosbasis}, no extra penalty on $q'$ or $q''$ is needed. Smoothness
is a property of the parameterisation, not something to be enforced.

\subsection{The inner block: eigenfunctions with the potential frozen}
\label{ssec:inner}

The unknown eigenfunctions, unlike the potential, admit no useful finite
parameterisation, and we represent each by a feed-forward network
 $\mathcal{N}_i(\cdot\,;\bm\theta_i)$, one per mode, writing
 $\bm\theta = (\bm\theta_1,\dots,\bm\theta_N)$.

\paragraph{Fourier features.}
The input to $\mathcal{N}_i$ is not $x$ but a fixed feature vector built from
sinusoids,
\begin{equation}
  \gamma^{\mathrm{DD}}(x) = \bigl(x,\ \sin(\pi x),\ \dots,\ \sin(s\pi x)\bigr),
  \qquad
  \gamma^{\mathrm{DN}}(x) = \bigl(1,\ \cos(\pi x),\ \dots,\ \cos((s-1)\pi x)\bigr),
  \label{eq:features}
\end{equation}
where $s\ge1$. Plain networks exhibit \emph{spectral bias}, learning smooth
components far faster than oscillatory ones
\cite{Rahaman2019,Tancik2020,WangPerdikaris2021}. The highest modes have about $N/2$ half waves, so the oscillation is supplied as an input feature rather than
synthesised. The raw coordinate $x$ is appended in the (DD)
case because every $\sin(s\pi x)$ vanishes at both endpoints, which makes the
low-mode correction harder to represent from sines alone. In the
(DN) case the constant $\cos(0)=1$ already plays that role. The
frequencies are fixed integers, not trainable parameters.

\paragraph{Hard-constrained trial solutions.}
Rather than penalising boundary violations we impose them exactly, as
first proposed in \cite{Lagaris1998}. Let $n$ be the mode number within the
family, so $n=1,\dots,N_{\mathrm{DD}}$ in (DD) and $n=1,\dots,N_{\mathrm{DN}}$ in (DN), and let $i=i(\beta,n)$ be the corresponding global index. The trial solution of mode $i$ is
\begin{align}
  \tilde u_i^{\mathrm{DD}}(x;\bm\theta_i)
    &= \sin(n\pi x) \;+\; x(1-x)\,\mathcal{N}_i(\gamma^{\mathrm{DD}}(x);\bm\theta_i),
    \label{eq:ansatzD}\\
  \tilde u_i^{\mathrm{DN}}(x;\bm\theta_i)
    &= \sin\!\bigl((n-\tfrac12)\pi x\bigr) \;+\; x(1-x)^2\,\mathcal{N}_i(\gamma^{\mathrm{DN}}(x);\bm\theta_i).
    \label{eq:ansatzN}
\end{align}
Each mode carries its own network with its own parameter block
 $\bm\theta_i$. Together the blocks form $\bm\theta$.

\begin{lemma}
\label{lem:ansatz}
For every $i$ and every parameter block $\bm\theta_i$,
 $\tilde u_i^{\mathrm{DD}}$ satisfies \eqref{eq:bcD} and
 $\tilde u_i^{\mathrm{DN}}$ satisfies \eqref{eq:bcN}.
\end{lemma}

\begin{proof}
For (DD), $\sin(n\pi x)$ vanishes at $x=0$ and $x=1$, and so does the factor
 $x(1-x)$ multiplying the network. For (DN), $\sin((n-\tfrac12)\pi x)$ and
 $x(1-x)^2$ vanish at $x=0$, and
 $\frac{d}{dx}\sin((n-\tfrac12)\pi x)\big|_{x=1}
=(n-\tfrac12)\pi\cos((n-\tfrac12)\pi)=0$, while
 $\frac{d}{dx}\bigl[x(1-x)^2\mathcal{N}_i\bigr]\big|_{x=1}=0$ because
 $(1-x)^2$ has a double zero there.
\end{proof}

Hard enforcement of Dirichlet conditions by a distance-type factor is
standard. The Neumann case is less common, and has recently been
treated for forward problems in \cite{Straub2025}. The leading terms of
\eqref{eq:ansatzD}--\eqref{eq:ansatzN} are the free eigenfunctions
\eqref{eq:free} of the correct index (up to a normalisation), so with the output layer initialised
near zero, each network begins at a function with the correct number of
interior zeros. This favours the correct mode at the start of the training procedure.

\paragraph{Normalisation.}
For each mode $i$ we normalise its trial solution
\eqref{eq:ansatzD}--\eqref{eq:ansatzN},
\begin{equation}
  u_i(x;\bm\theta_i) \;=\; \frac{\tilde u_i(x;\bm\theta_i)}
                               {\norm{\tilde u_i(\cdot\,;\bm\theta_i)}_{L^2}},
  \label{eq:normalise}
\end{equation}
which fixes the arbitrary scale. For readability, the dependence of the
network $\mathcal{N}_i$ on the feature vector \eqref{eq:features} is suppressed in the
notation from here on, so the network input $\gamma(x)$ is written as $x$. The leading terms and the boundary factors of \eqref{eq:ansatzD}--\eqref{eq:ansatzN},  by contrast, are explicit functions of the coordinate $x$.

Since the leading term of \eqref{eq:ansatzD}--\eqref{eq:ansatzN} does not
depend on $\bm\theta_i$, the denominator is never zero in practice. The trial solutions
can never collapse onto the trivial solution $u\equiv0$, which satisfies the
differential equation for every $q$ and every value of $\lambda$. Because
the normalisation is built into the trial solution rather than imposed by a
penalty, no weight has to be chosen and the constraint holds exactly at
every step.

\paragraph{The residual and the physics loss.}
Throughout the remainder of this subsection $u_i(\cdot\,;q_{\bm c})$ denotes
the exact $i$-th eigenfunction of $A_{q_{\bm c}}^{\beta(i)}$. Both
 $u_i(\cdot\,;\bm\theta_i)$, in the sense of \eqref{eq:normalise}, and
 $u_i(\cdot\,;q_{\bm c})$ have unit $L^2$ norm. For $i=1,\dots,N$ define
\begin{equation}
  r_i(x;\bm\theta_i,\bm c)
  \;:=\; -u_i''(x;\bm\theta_i) + q_{\bm c}(x)\,u_i(x;\bm\theta_i)
         - \lambda_i^{\star}\,u_i(x;\bm\theta_i),
  \label{eq:residual}
\end{equation}
and the physics loss
\begin{equation}
  \mathcal{L}_{\mathrm{phys}}(\bm\theta,\bm c)
  \;=\; \frac{1}{N}\sum_{i=1}^{N}
        \norm{r_i(\cdot\,;\bm\theta_i,\bm c)}_{L^2}^{2}.
  \label{eq:Lphys}
\end{equation}

Note that \eqref{eq:residual} does not contain the eigenvalue as a
trainable parameter. Here the eigenvalues are data, so no selection among
modes arises (see Section~\ref{sec:sota}), and the following becomes
available.

\begin{lemma}[Exact value of the inner minimum]
\label{lem:innerfloor}
Let $A$ be self-adjoint with discrete spectrum and let $\lambda\in\R$. Then
\begin{equation}
  \min_{u\in\mathcal{D}(A),\ \norm{u}_{L^2}=1} \norm{(A-\lambda)u}_{L^2}
  \;=\; \dist\bigl(\lambda,\spec(A)\bigr),
  \label{eq:innerfloor}
\end{equation}
attained at an eigenfunction of the eigenvalue nearest $\lambda$.
\end{lemma}

\begin{proof}
This is immediate from the spectral theorem \cite{Davies1995}. Let
 $\{\psi_k\}$ be an orthonormal eigenbasis, $A\psi_k=\nu_k\psi_k$, and
 $u=\sum_k a_k\psi_k$ with $\sum_k a_k^2=1$. Then
 $(A-\lambda)u=\sum_k a_k(\nu_k-\lambda)\psi_k$, so
\begin{equation*}
\norm{(A-\lambda)u}_{L^2}^2 = \sum_k a_k^2(\nu_k-\lambda)^2
\;\ge\; \bigl(\min_k\abs{\nu_k-\lambda}\bigr)^2\sum_k a_k^2
= \dist\bigl(\lambda,\spec(A)\bigr)^2,
\end{equation*}
with equality precisely when $a_k$ vanishes off the minimising indices.
\end{proof}

In simple words, Lemma~\ref{lem:innerfloor} says that the smallest residual
attainable at a given spectral value is the distance from that value to
the nearest actual eigenvalue. Since $\lambda_i^{\star}$ is data rather than an unknown, the
right-hand side of \eqref{eq:innerfloor} is the quantity the outer
block seeks to reduce by moving $\bm c$.

Applying the lemma mode by mode, for the operator
 $A_{q_{\bm c}}^{\beta(i)}$, if the
network for mode $i$ could represent any normalised function in
 $\mathcal{D}(A_{q_{\bm c}}^{\beta(i)})$, the inner minimum would satisfy
\begin{equation}
  \min_{\bm\theta}\ \mathcal{L}_{\mathrm{phys}}(\bm\theta,\bm c)
  \;=\; \frac{1}{N}\sum_{i=1}^{N}
        \dist\bigl(\lambda_i^{\star},\spec(A_{q_{\bm c}}^{\beta(i)})\bigr)^{2}.
  \label{eq:reduced-ideal}
\end{equation}
The following things stand between \eqref{eq:reduced-ideal} and what the algorithm
computes. The networks do not search over all of
 $\mathcal{D}(A_{q_{\bm c}}^{\beta(i)})$ but over the function class
\eqref{eq:ansatzD}--\eqref{eq:ansatzN}, and the loss is evaluated by
quadrature. Additionally, even when \eqref{eq:reduced-ideal} holds exactly,
the distance to the spectrum is not automatically the same-index spectral
error, i.e., the eigenvalue of $A_{q_{\bm c}}^{\beta(i)}$ nearest to
 $\lambda_i^{\star}$ may not be the one with index $i$.

\begin{assumption}\label{ass:expressive}
The function class \eqref{eq:ansatzD}--\eqref{eq:ansatzN} contains, for every
 $\bm c$ in the region visited and each $i=1,\dots,N$, a normalised function
within $\mathcal{O}(\varepsilon)$ in $H^{2}(0,1)$ of the eigenfunction
 $u_i(\cdot\,;q_{\bm c})$, and the quadrature error in \eqref{eq:Lphys} is
 $o(\varepsilon^2)$.
\end{assumption}

\begin{assumption}\label{ass:sameindex}
For every $\bm c$ in the region visited and each $i=1,\dots,N$, the eigenvalue
of $A_{q_{\bm c}}^{\beta(i)}$ nearest to $\lambda_i^{\star}$ is
 $\lambda_i(q_{\bm c})$.
\end{assumption}

Assumption~\ref{ass:expressive} is an approximation statement. The
architecture is rich enough to approximate the true eigenfunctions to the
accuracy the outer block needs. It does not claim that the networks are exact
eigenfunctions at every iteration, only that they are capable of becoming so
as the outer iterate approaches a solution. Section~\ref{ssec:cost} reports
the attained eigenfunction errors a posteriori and verifies that they are
consistent with this assumption.

Assumption~\ref{ass:sameindex} is a spectral-separation statement. It
requires that the data $\lambda_i^{\star}$ remain closer to their intended
eigenvalues than to any others throughout the iterations. This is reasonable
when the initial guess is already relatively close to the correct potential (for instance, when initialised from the mean as in
Remark~\ref{rem:asym}), and when the eigenvalues are well separated relative
to the truncation error. In the experiments below the ordering of the
computed eigenvalues matches the indexing of the data.

Lemma~\ref{lem:ansatz} makes no smoothness requirement on the network, since the
boundary factors alone carry the boundary conditions. The physics loss
\eqref{eq:Lphys}, however, involves the second derivative of the trial
solutions, so we use a smooth activation throughout ($\tanh$, see
Table~\ref{tab:hyper}). The trial solutions are then $C^{\infty}$, and with
Lemma~\ref{lem:ansatz} this places them in
 $\mathcal{D}(A_{q_{\bm c}}^{\beta})$. The smoothness supplies the $H^{2}$ regularity, the boundary factors the boundary conditions.

\begin{proposition}[Reduced objective]
\label{prop:reduced}
Under Assumptions~\ref{ass:expressive} and~\ref{ass:sameindex},
\begin{equation}
  \frac{1}{N}\norm{\mathcal{F}(q_{\bm c})-\Lambda^{\star}}_2^2
  \;\le\;
  \Psi(\bm c)
  \;:=\; \inf_{\bm\theta}\ \mathcal{L}_{\mathrm{phys}}(\bm\theta,\bm c)
  \;\le\;
  \frac{1}{N}\norm{\mathcal{F}(q_{\bm c})-\Lambda^{\star}}_2^2
  + \mathcal{O}(\varepsilon^{2}),
  \label{eq:reduced}
\end{equation}
where $\varepsilon$ is the accuracy of Assumption~\ref{ass:expressive} and
the implied constant depends only on $\norm{q_{\bm c}}_{L^\infty}$,
$\max_i\abs{\lambda_i^{\star}}$ and the constant in
Assumption~\ref{ass:expressive}.
\end{proposition}

\begin{proof}
Fix $\bm c$ and write $A_i:=A_{q_{\bm c}}^{\beta(i)}$ and
 $d_i:=\lambda_i(q_{\bm c})-\lambda_i^{\star}$. The residual $r_i$ involves
only $\bm\theta_i$, so the infimum in $\Psi$ decomposes over
modes.

\emph{Lower bound.} By \eqref{eq:normalise} and the preceding paragraph,
every choice of $\bm\theta$ gives normalised trial solutions in
 $\mathcal{D}(A_i)$, so Lemma~\ref{lem:innerfloor} gives, term by term,
 $\norm{r_i}_{L^2}^{2}\ge\dist(\lambda_i^{\star},\spec(A_i))^{2}$. Then,
Assumption~\ref{ass:sameindex} identifies the nearest eigenvalue as
 $\lambda_i(q_{\bm c})$, so this equals $d_i^{2}$. Averaging over $i$ gives
the lower bound.

\emph{Upper bound.} Write $\psi_i:=u_i(\cdot\,;q_{\bm c})$ for brevity. By
Assumption~\ref{ass:expressive} there are, for each $i$, parameters
 $\bm\theta_i^{*}$ such that the normalised trial solution
 $u_i(\cdot\,;\bm\theta_i^{*})$ lies in $\mathcal{D}(A_i)$ and satisfies
 $\norm{u_i(\cdot\,;\bm\theta_i^{*})-\psi_i}_{H^{2}}\le C\varepsilon$, for
some $C>0$. Set $w_i:=u_i(\cdot\,;\bm\theta_i^{*})-\psi_i$ and write $r_i$ for $r_i(\cdot\,;\bm\theta_i^{*},\bm c)$. Since $\psi_i$ is an eigenfunction
with eigenvalue $\lambda_i(q_{\bm c})$ we have
 $(A_i-\lambda_i^{\star})\psi_i=d_i\psi_i$, so
\begin{equation*}
  r_i \;=\; (A_i-\lambda_i^{\star})\,u_i(\cdot\,;\bm\theta_i^{*})
      \;=\; d_i\psi_i + (A_i-\lambda_i^{\star})w_i .
\end{equation*}
Expanding the square,
\begin{equation*}
  \norm{r_i}_{L^2}^{2}
  = d_i^{2}\norm{\psi_i}_{L^2}^{2}
    + 2d_i\,\langle \psi_i,(A_i-\lambda_i^{\star})w_i\rangle_{L^2}
    + \norm{(A_i-\lambda_i^{\star})w_i}_{L^2}^{2},
\end{equation*}
where $\norm{\psi_i}_{L^2}=1$. For the middle term, self-adjointness of
 $A_i$ gives
\begin{equation*}
  \langle \psi_i,(A_i-\lambda_i^{\star})w_i\rangle_{L^2}
  = \langle (A_i-\lambda_i^{\star})\psi_i, w_i\rangle_{L^2}
  = d_i\,\langle \psi_i,w_i\rangle_{L^2},
\end{equation*}
and since $u_i(\cdot\,;\bm\theta_i^{*})=\psi_i+w_i$ and $\psi_i$ both have
unit $L^2$ norm,
\begin{equation*}
  1 = \norm{\psi_i+w_i}_{L^2}^{2}
    = 1 + 2\langle \psi_i,w_i\rangle_{L^2} + \norm{w_i}_{L^2}^{2},
  \qquad\text{so}\qquad
  \langle \psi_i,w_i\rangle_{L^2} = -\tfrac12\norm{w_i}_{L^2}^{2}.
\end{equation*}
Substituting gives the identity
\begin{equation}
  \norm{r_i}_{L^2}^{2}
  = d_i^{2}\;-\;d_i^{2}\norm{w_i}_{L^2}^{2}
    \;+\;\norm{(A_i-\lambda_i^{\star})w_i}_{L^2}^{2}.
  \label{eq:upperidentity}
\end{equation}
The middle term is non-positive. For the last, the triangle inequality and
 $\norm{q_{\bm c}w_i}_{L^2}\le
\norm{q_{\bm c}}_{L^\infty}\norm{w_i}_{L^2}$ give
\begin{equation*}
  \norm{(A_i-\lambda_i^{\star})w_i}_{L^2}
  \;=\; \norm{-w_i''+q_{\bm c}w_i-\lambda_i^{\star}w_i}_{L^2}
  \;\le\; \norm{w_i''}_{L^2}
        + \bigl(\norm{q_{\bm c}}_{L^\infty}+\abs{\lambda_i^{\star}}\bigr)
          \norm{w_i}_{L^2}.
\end{equation*}
Both $\norm{w_i''}_{L^2}$ and $\norm{w_i}_{L^2}$ are bounded by
 $\norm{w_i}_{H^{2}}$, since
 $\norm{w}_{H^2}^2=\norm{w}_{L^2}^2
+\norm{w'}_{L^2}^2+\norm{w''}_{L^2}^2$. Hence
 $\norm{(A_i-\lambda_i^{\star})w_i}_{L^2}\le C'\varepsilon$ with
 $C'=C\bigl(1+\norm{q_{\bm c}}_{L^\infty}+\max_i\abs{\lambda_i^{\star}}\bigr)$,
uniform in $i$, and \eqref{eq:upperidentity} gives
 $\norm{r_i}_{L^2}^{2}\le d_i^{2}+C'^{2}\varepsilon^{2}$. Averaging over $i$ and using $\mathcal{F}(q_{\bm c})=(\lambda_i(q_{\bm c}))_{i=1}^{N}$ gives
the upper bound. The quadrature contributes a further $o(\varepsilon^{2})$.
\end{proof}

\paragraph{The total loss.}
The loss minimised by the inner block augments the physics loss
\eqref{eq:Lphys} by an orthogonality term. Given $\bm c$, we minimise over
 $\bm\theta$ \begin{equation}
  \mathcal{L}_{\mathrm{in}}(\bm\theta;\bm c)
  \;=\;
  \underbrace{\frac1N\sum_{i=1}^{N}\int_0^1 r_i(x;\bm\theta_i,\bm c)^2\,dx}_{\text{physics}}
  \;+\;
  w_{\perp}\underbrace{\sum_{\substack{i<j\\ \beta(i)=\beta(j)}}
    \Bigl(\int_0^1 u_i\,u_j\Bigr)^{2}}_{\text{orthogonality}}
  \label{eq:Lin}
\end{equation}

The second term encodes the orthogonality of eigenfunctions belonging to
distinct eigenvalues of a self-adjoint operator, and restricts the inner
sum to pairs within the same family, since eigenfunctions of the two
distinct operators $A^{\mathrm{DD}}$ and $A^{\mathrm{DN}}$ are not
orthogonal in general. It discourages two networks within a family from
collapsing onto the same mode. No boundary term appears, by
Lemma~\ref{lem:ansatz}, and no normalisation term, by
\eqref{eq:normalise}. These are the only two terms in the objective. The
orthogonality weight $w_{\perp}>0$ sets the relative importance of the two
terms and is a hyperparameter. As with any physics-informed objective, the
balance between the equation residual and auxiliary constraints may
require tuning in general \cite{Krishnapriyan2021,WangPerdikaris2021}. For
the needs of our study, we keep it fixed (Table~\ref{tab:hyper}).

\begin{remark}
\label{rem:norq}
A natural-looking addition to \eqref{eq:Lin} would be the term giving the
Rayleigh quotient error
 $\sum_i(\mathcal{R}(u_i,q_{\bm c})-\lambda_i^{\star})^2$. We do not use it,
for a structural reason. For an incorrect $q$ a network can attain $\mathcal{R}(u_i,q_{\bm c})=\lambda_i^{\star}$ exactly by distorting $u_i$ away from the eigenfunction. Such a term therefore admits minimisers that
converge it to zero while the physics residual worsens, and with a large enough weight the optimiser takes that trade. The residual \eqref{eq:residual}
avoids this issue. By Lemma~\ref{lem:innerfloor} its floor is the actual
eigenvalue mismatch. The Rayleigh quotient does enter the method, but only
in the outer block.
\end{remark}

\begin{remark}
\label{rem:scaling}
The residuals in \eqref{eq:Lin} are not rescaled per mode. A per-mode
scaling by $\mu_i$ would weight mode $i$ by $\mu_i^{-2}$, and since the reference eigenvalues grow quadratically with the mode number, the scaled residuals  $\norm{r_i}_{L^2}/\mu_i$ would drive the low modes to high accuracy while tolerating absolute errors in the high modes larger by about $N^{2}$. This is the loss-balancing problem of \cite{WangPerdikaris2021}, avoided here because the correct balance is known in advance. No initial imbalance arises either. The trial solutions start at the reference eigenfunctions, so  $r_i=(\mu_i+c_0-\lambda_i^{\star})\varphi_i$, and the prefactors are comparable in size across modes, so no mode starts at a disadvantage.
\end{remark}

\begin{remark}
\label{rem:heldout}
The integrals in \eqref{eq:Lin} are evaluated on a deterministic quadrature
grid. We additionally monitor the physics loss \eqref{eq:Lphys} on an
independent held-out set never used in training, at the same $\bm c$ as the
training loss. A large discrepancy would indicate that the networks are
interpolating the quadrature nodes rather than solving the differential
equation, a failure invisible in the training loss.
\end{remark}

Proposition~\ref{prop:reduced} justifies the alternation. The inner minimum, viewed as a function of $\bm c$, is the squared spectral residual we wish to make small. The two blocks do not
minimise the same quantity. The inner block minimises the loss \eqref{eq:Lin}
over the networks with $\bm c$ frozen, while the outer block updates $\bm c$
through the Rayleigh quotient of the current trial solutions. The two coincide
when the $u_i(\cdot\,;\bm\theta_i)$ are eigenfunctions of
$A_{q_{\bm c}}^{\beta(i)}$ and differ only at second order otherwise, which is
what makes the substitution legitimate.

\subsection{The outer block: variable projection of the potential}
\label{ssec:outer}

\begin{proposition}[Affine dependence]
\label{prop:affine}
Fix $u_1,\dots,u_N$ in $H^{2}(0,1)$ with $\norm{u_i}_{L^2}\neq0$. Then the
Rayleigh quotient \eqref{eq:rayleigh} of each $u_i$ at the trial potential
 $q_{\bm c}$ of \eqref{eq:qc} is an affine function of the coefficient vector
 $\bm c\in\R^{K+1}$,
\begin{equation}
  \mathcal{R}(u_i,q_{\bm c}) \;=\; a_i + (J\bm c)_i,
  \qquad
  a_i = \frac{\int_0^1 (u_i')^2}{\int_0^1 u_i^2},
  \qquad
  J_{ik} = \frac{\int_0^1 u_i^2\,\phi_k}{\int_0^1 u_i^2},
  \label{eq:affine}
\end{equation}
with $a_i\in\R$ independent of $\bm c$ and $J\in\R^{N\times(K+1)}$ the
matrix with entries $J_{ik}$. 
\end{proposition}

\begin{proof}
Fix $i$ and substitute \eqref{eq:qc} into the numerator of
\eqref{eq:rayleigh}. By linearity of the integral,
\begin{equation*}
  \int_0^1 q_{\bm c}\,u_i^2\,dx
    \;=\; \sum_{k=0}^{K} c_k \int_0^1 u_i^2\phi_k\,dx,
\end{equation*}
a linear function of $\bm c$. The term $\int_0^1 (u_i')^2\,dx$ does not
involve $\bm c$, so the numerator is
\begin{equation*}
  \int_0^1 (u_i')^2\,dx \;+\; \sum_{k=0}^{K} c_k \int_0^1 u_i^2\phi_k\,dx
  \;=\; \norm{u_i}_{L^2}^{2}\,\bigl(a_i + (J\bm c)_i\bigr),
\end{equation*}
with $a_i$ and $J_{ik}$ as in \eqref{eq:affine}. The denominator is
 $\norm{u_i}_{L^2}^{2}$, a positive constant independent of $\bm c$. Dividing
by it leaves the affine function \eqref{eq:affine}. Since $i$ was arbitrary,
this holds for all $i=1,\dots,N$.
\end{proof}

Here affine means linear in $\bm c$ up to the
constant offset $a_i$, which is the Rayleigh quotient of $u_i$ at the zero
potential.

\begin{remark}
    The $u_i$ are not required to be eigenfunctions of any operator. In the
algorithm they are the normalised network outputs of the inner block,
computed at the current potential $q_{\bm c}$, so they are only
approximately eigenfunctions of $A_{q_{\bm c}}$. The update remains well
defined at every outer step precisely because the affine form holds for arbitrary functions.
\end{remark}

Minimising the Rayleigh-quotient residual over $\bm c$ with the trial
solutions held fixed,
\begin{equation}
  \Phi(\bm c) \;=\; \norm{\bm a + J\bm c - \Lambda^{\star}}_2^{2},
  \label{eq:outerobj}
\end{equation}
is an ordinary linear least-squares problem, which is the eliminated block
of a variable-projection scheme \cite{GolubPereyra1973, OLearyRust2013}, whose solution is
characterised by the normal equations
\begin{equation}
 J^{\!\top}J\,\bm c \;=\; J^{\!\top}\bigl(\Lambda^{\star}-\bm a\bigr).
  \label{eq:normaleq}
\end{equation}


This is what the outer step computes, at every iteration. In the
ideal case where the $u_i$ are the exact eigenfunctions of
 $A_{q_{\bm c}}$ for the current $\bm c$, the model \eqref{eq:affine}
reproduces $\mathcal{F}(q_{\bm c})$ there. By \eqref{eq:hf}, $J$ is the
matrix of the Fr\'echet derivative $\mathcal{F}'(q_{\bm c})$ in the cosine
coordinates, so \eqref{eq:outerobj} is then a Gauss--Newton step for the
spectral residual. With the approximate trial solutions that the inner
block supplies, the same step is the inexact version of it. 

Proposition~\ref{pr:square} shows that the reference matrix $J_0$ has full
column rank at the truncations used. The matrix actually assembled by the
method is $J$, built from the current eigenfunctions rather than the reference
ones, so full rank of $J_0$ is no guarantee that $J$ is well conditioned. In
the numerical examples that follow we monitor $\kappa_2(J)$ at every outer
step and the observed values are reported in Section~\ref{ssec:conditioning}. No damping is applied, since the monitoring shows no ill-conditioning in practice. The cost of the outer step is one small dense solve of size $K+1$, obtained
without iteration.

\subsection{Truncation error and how the projection distributes it}
\label{ssec:truncation}

Truncation has one further effect on the outer solve. It does not only
limit the resolution. It also makes the data inconsistent with the model. Let $q^{\dagger}$ be the true potential and
 $\bm c^{\dagger}$ the coefficients \eqref{eq:ctrue} of its projection
 $q_K^{\dagger}$ onto $V_K$. Since the given data came from $q^{\dagger}$ and
not from its truncation,
\begin{equation}
  \delta \;:=\; \bigl\lVert\mathcal{F}\bigl(q_K^{\dagger}\bigr)
                -\Lambda^{\star}\bigr\rVert_2 \;>\; 0
  \label{eq:modelerror}
\end{equation}
in general. The question is what the projection step does with that
inconsistency. 

\begin{proposition}[Error of the projection step]
\label{prop:lserror}
Assume that the matrix $J$ of \eqref{eq:affine} has full column rank,
and let $\bm c$ denote the solution of the normal equations
\eqref{eq:normaleq}. With the reference coefficients $\bm c^{\dagger}$ of \eqref{eq:ctrue} put
 $\bm r^{\dagger}:=\bm a+J\bm c^{\dagger}-\Lambda^{\star}$,
and let $\Pi$ be the orthogonal projector onto $\operatorname{range}J$.
Then
\begin{equation}
  \bm c-\bm c^{\dagger} \;=\; -J^{+}\Pi\,\bm r^{\dagger}\ \textrm{(coefficient error)},
  \qquad
  \bm a+J\bm c-\Lambda^{\star} \;=\; (I-\Pi)\,\bm r^{\dagger}\ \textrm{(achieved residual)},
  \label{eq:lssplit}
\end{equation}
where $J^{+}=(J^{\top}J)^{-1}J^{\top}$ is the pseudoinverse, and consequently
\begin{equation}
  \norm{\bm c-\bm c^{\dagger}}_2
  \;\le\;
  \frac{\norm{\Pi\,\bm r^{\dagger}}_2}{\sigma_{\min}(J)}
  \;=\;
  \frac{\sqrt{\;\norm{\bm r^{\dagger}}_2^{2}
       -\norm{\bm a+J\bm c-\Lambda^{\star}}_2^{2}\;}}
       {\sigma_{\min}(J)} .
  \label{eq:amplification}
\end{equation}
\end{proposition}

\begin{proof}
Full column rank makes $J^{\top}J$ invertible, so
 $J^{+}:=(J^{\top}J)^{-1}J^{\top}$ satisfies $J^{+}J=I$, and
 $\Pi:=JJ^{+}$ is symmetric and idempotent with $\Pi J=J$, so it is the
orthogonal projector onto $\operatorname{range}J$. In particular
 $J^{\top}(I-\Pi)=0$, $J^{+}(I-\Pi)=0$ and $(I-\Pi)J=0$.

The normal equations \eqref{eq:normaleq} have the unique solution
 $\bm c=J^{+}(\Lambda^{\star}-\bm a)$. For the coefficients, using
 $J^{+}J=I$,
\[
  \bm c-\bm c^{\dagger}
  \;=\;
  J^{+}\bigl(\Lambda^{\star}-\bm a\bigr)-J^{+}J\,\bm c^{\dagger}
  \;=\;
  -J^{+}\bigl(\bm a+J\bm c^{\dagger}-\Lambda^{\star}\bigr)
  \;=\;
  -J^{+}\bm r^{\dagger}
  \;=\;
  -J^{+}(\Pi\bm r^{\dagger}+(I-\Pi)\bm r^{\dagger})
\]
where the second term vanishes, and therefore gives the first
identity of \eqref{eq:lssplit}. For the second identity, 
since 
\[
J\bm c = JJ^{+}(\Lambda^{\star}-\bm a)=\Pi (\Lambda^{\star}-\bm a),
\]
then
\[
  \bm a+J\bm c-\Lambda^{\star}
  \;=\;
  -\,(I-\Pi)\bigl(\Lambda^{\star}-\bm a\bigr)
  \;=\;
  (I-\Pi)\,\bm r^{\dagger},
\]
because $(I-\Pi)J=0$.

The singular values of $J^{+}$ are the reciprocals of those of $J$, so
 $\norm{J^{+}}_2=1/\sigma_{\min}(J)$ and
\[
  \norm{\bm c-\bm c^{\dagger}}_2
  \;\le\;
  \frac{\norm{\Pi\bm r^{\dagger}}_2}{\sigma_{\min}(J)}.
\]
Since $\Pi$ is an orthogonal projector, $\norm{\bm v}_2^{2}
=\norm{\Pi\bm v}_2^{2}+\norm{(I-\Pi)\bm v}_2^{2}$ for every $\bm v$.
Applied to $\bm r^{\dagger}$, together with the second identity of
\eqref{eq:lssplit}, this turns the numerator of the preceding bound into
 $\bigl(\norm{\bm r^{\dagger}}_2^{2}
-\norm{\bm a+J\bm c-\Lambda^{\star}}_2^{2}\bigr)^{1/2}$, which is the
last equality in \eqref{eq:amplification}, and shows
 $\norm{\bm a+J\bm c-\Lambda^{\star}}_2\le\norm{\bm r^{\dagger}}_2$, so
the square root is real.
\end{proof}

The full column rank hypothesis makes the minimiser of \eqref{eq:outerobj}
unique and the bound finite. It holds for $J_0$ by
Proposition~\ref{pr:square}, and for the assembled $J$ it is checked
numerically (Section~\ref{ssec:conditioning}).

The identities are the standard geometry of the linear least-squares
problem \cite{NocedalWright2006}. What the proposition adds is their
reading in the present setting. The mismatch $\bm r^{\dagger}$ splits
into two orthogonal components
\begin{equation*}
  \bm r^{\dagger}\;=\;\Pi\bm r^{\dagger}+(I-\Pi)\bm r^{\dagger}.
\end{equation*}
The first component lies in the range of $J$, so the least-squares step absorbs it into the
coefficients, at the price of shifting them away from
 $\bm c^{\dagger}$ by $J^{+}\Pi\bm r^{\dagger}$, of size at most
 $\norm{\Pi\bm r^{\dagger}}_2/\sigma_{\min}(J)$. The second component
is orthogonal to every achievable prediction, since $(I-\Pi)J=0$, so
no choice of $\bm c$ can reach it. It stays unchanged as the
achieved residual of \eqref{eq:outerobj}. The norm of the achieved
residual is therefore the size of the part of the inconsistency
 $\bm r^{\dagger}$ that could not be absorbed into the coefficients.

The orthogonal complement of $\operatorname{range}J$, in which the
unreachable component lives, has dimension $N-K-1$. At the square truncation $K=N-1$ the range is all of $\R^{N}$ and $J$ is bijective, so $\Pi=I$ and no part of the mismatch can be left in
the residual. The entire mismatch
is absorbed into the coefficients, and the achieved residual vanishes
(up to the solver floor). At $K=N-2$ the complement is
one-dimensional, and part of the mismatch is left in the residual
instead (Section~\ref{ssec:Kablation}).

The proposition is exact for the linear problem that each outer step
solves, and its residuals are quantities of that problem. In practice
they are replaced by the measurable nonlinear ones, $\delta$ of
\eqref{eq:modelerror} for $\norm{\bm r^{\dagger}}_2$ and $\eta$ of
\eqref{eq:eta} for the achieved residual, which agree up to the
accuracy of the affine model. By Lemma~\ref{lem:stationarity} that is
second order in the eigenfunction error.

\subsection{Initialisation, curriculum and optimisers}
\label{ssec:optimisers}

\paragraph{Initialisation.}
As mentioned in Remark~\ref{rem:asym}, the eigenvalues corresponding to
a potential $q$ satisfy $\lambda_n=\mu_n+\int_0^1q+o(1)$ as
 $n\to\infty$. We therefore set
\begin{equation}
  c_0^{(0)} = \frac{1}{N}\sum_{i=1}^{N}\bigl(\lambda_i^{\star}-\mu_i\bigr),
  \qquad
  c_k^{(0)} = 0 \quad (k\ge1),
  \label{eq:init}
\end{equation}
so the initial guess is a constant potential. Formula \eqref{eq:init}
uses only the given eigenvalues and the reference spectrum
\eqref{eq:free}, both admissible inputs, and yields an estimate rather
than the exact mean. 

\paragraph{Curriculum.}
Before the alternating loop begins, the networks are trained with
 $\bm c$ frozen while the active mode set is enlarged progressively:
 $\{u_1\}$, $\{u_1,u_2\}$, and so on through family (DD), then family
(DN). Higher modes oscillate faster and are harder to fit, so letting
the lower ones settle first gives a better-behaved optimisation path.
Curriculum strategies \cite{Bengio2009} are a known remedy for the
loss landscapes that cause physics-informed networks to fail
\cite{Krishnapriyan2021}, and variants developed for eigenvalue problems
have appeared recently \cite{KimCurriculum2026}. Here the curriculum can
be indexed by mode number, since during the warm-up the eigenvalues are
data and only the eigenfunctions are unknown. During the warm-up the physics term of
\eqref{eq:Lin} is averaged over the currently active modes.

The following optimisers act on the networks of the inner block. The coefficients $\bm c$ are never
updated by optimisation methods, and the outer block contains no optimiser
at all. 

\paragraph{Adam.}
A first-order adaptive method \cite{KingmaBa2015}, robust to poor
initialisations and inexpensive per iteration but slow to high accuracy.
It is used for the curriculum warm-up and for the first part of each
inner solve.

\paragraph{L-BFGS.}
A limited-memory quasi-Newton method \cite{ByrdLBFGSB1995, LiuNocedal1989},
converging to high accuracy from a reasonable starting iterate. It is
applied to the network parameters at the end of every inner solve and
before every final projection. The accuracy of $u_i$ controls the
accuracy of $\bm a$ and $J$ in \eqref{eq:affine}, hence of the outer
update, and Adam alone leaves the eigenfunctions too inaccurate for
\eqref{eq:normaleq} to be meaningful.

\subsection{The algorithm}
\label{sec:algorithm}

\begin{algorithm}[t]
\caption{VP-PINN for the inverse Sturm--Liouville problem}
\label{alg:vppinn}
\begin{algorithmic}[1]
\Require given spectra $\Lambda^{\star}\in\R^{N}$, truncation order $K$,
         step tolerance $\epsilon_{\mathrm{c}}$, maximum number of outer steps $T$,
         number of polish steps $P$
         \Ensure coefficients $\bm c$ defining $q_{\bm c}$, and eigenfunctions
        $u_1,\dots,u_N$ \Statex \textbf{Stage 0 (initialization)}
\State $\mu_i \gets$ reference eigenvalues \eqref{eq:free},
       $\bm c^{(0)} \gets$ \eqref{eq:init}
\State initialize $\bm\theta$ with near-zero output layers, so that
       $u_i \approx \varphi_i$ \Statex \textbf{Stage I (curriculum warm-up, $\bm c$ frozen, Adam)}
\For{$n = 1,\dots,N_{\mathrm{DD}}$}
  \State minimize $\mathcal{L}_{\mathrm{in}}$ over $\bm\theta$ with active set
         $\{u_1^{\mathrm{DD}},\dots,u_n^{\mathrm{DD}}\}$ \EndFor
\For{$n = 1,\dots,N_{\mathrm{DN}}$}
  \State minimize $\mathcal{L}_{\mathrm{in}}$ over $\bm\theta$ with active set
         $\{u_1^{\mathrm{DD}},\dots,u_{N_{\mathrm{DD}}}^{\mathrm{DD}}\}
          \cup\{u_1^{\mathrm{DN}},\dots,u_n^{\mathrm{DN}}\}$ \EndFor
\Statex \textbf{Stage II (alternating variable projection)}
\For{$t = 1,2,\dots,T$}
  \State \textbf{inner (direct problem):} with $\bm c^{(t-1)}$ frozen,
         minimize $\mathcal{L}_{\mathrm{in}}$ over $\bm\theta$ by Adam,
         then by L-BFGS
  \State \textbf{check:} compare the held-out residual with the training
         residual \Comment{Remark~\ref{rem:heldout}}
  \State \textbf{outer (inverse problem):} with $\bm\theta$ frozen, assemble
         $\bm a, J$ from \eqref{eq:affine} and solve \eqref{eq:normaleq} to
         obtain $\bm c^{(t)}$   \State \textbf{monitor:} $\eta^{(t)} \gets
         \norm{\mathcal{F}(q_{\bm c^{(t)}})-\Lambda^{\star}}_2$          \Comment{external solver, not used for training}
  \If{$\norm{\bm c^{(t)}-\bm c^{(t-1)}}_2 < \epsilon_{\mathrm{c}}$}
     \textbf{break}
  \EndIf
\EndFor
\Statex \textbf{Stage III (polish)}
\For{$j = 1,\dots,P$}
  \State refine $\bm\theta$ by L-BFGS
  \State re-solve \eqref{eq:normaleq}
\EndFor
\State \Return $\bm c$, $\bm\theta$ \end{algorithmic}
\end{algorithm}

Algorithm~\ref{alg:vppinn} clarifies which problem is solved where. The
inner block solves the direct problem, since for a frozen potential the
minimizer of the residual is the eigenfunction of the eigenvalue nearest
$\lambda_i^{\star}$ (Lemma~\ref{lem:innerfloor}). The outer block solves the inverse problem by the linear
system \eqref{eq:normaleq}. The two parameter sets are never updated
simultaneously. The quantities $\bm a$ and $J$ are assembled from the
networks' own $u_i$ and $u_i'$ by quadrature, and the finite-difference solver that evaluates the monitor $\eta^{(t)}$ is external to everything the
algorithm computes.

All integrals in \eqref{eq:Lin} and \eqref{eq:affine}, and the norm in
\eqref{eq:normalise}, are evaluated by composite Simpson quadrature on a
fixed grid. The derivatives $u_i''$ come from automatic differentiation.
The true potential is used only for evaluation, after training.

\paragraph{Stopping criterion.}
The residual level reachable by the alternation depends on the
truncation, so a fixed residual threshold is not a uniform stopping
rule. We stop the outer loop when the projection no longer changes the coefficients,
\begin{equation}
  \bigl\lVert\bm c^{(t)}-\bm c^{(t-1)}\bigr\rVert_2 < \epsilon_{\mathrm{c}} ,
  \label{eq:stopping}
\end{equation}
which states that the alternation has converged regardless of the residual
level.

\paragraph{The spectral residual and its evaluation.}
The spectral residual $\eta$ of \eqref{eq:eta} is evaluated with an
independent finite-difference eigensolver on a uniform grid. Raw
finite-difference eigenvalues carry a discretization error that grows
rapidly with the mode number and would place a floor on $\eta$ unrelated to the method. We remove the leading term by the classical
correction
\cite{Paine1981}, which calibrates the
solver on the reference problem, whose exact spectrum is known in closed
form,
\begin{equation}
  \lambda_n^{\mathrm{corr}} = \lambda_n^{\mathrm{FD}}
     + \bigl(\mu_n^{\mathrm{exact}} - \mu_n^{\mathrm{FD}}\bigr),
  \label{eq:asymcorr}
\end{equation}
where $\mu_n^{\mathrm{FD}}$ are the finite-difference eigenvalues of
the free problem on the same grid.  After the correction the calculated solver floor is of order $10^{-6}$.

\section{Comparison with the state-of-the-art}
\label{sec:sota}

\paragraph{Relation to the classical schemes.}
The classical approach to this problem is to seek a potential whose computed
eigenvalues match the prescribed ones, and to solve the resulting nonlinear
system iteratively. This is done by fixed-point iteration in \cite{HaldRR1978}, and by
Newton or quasi-Newton methods in
\cite{AcetoGhelardoniMagherini2012,AndrewTwoSpectra2006,GaoBVM2014,GaoFuChen2023}.
A weighted least-squares functional of the eigenvalue mismatch, whose gradient
is expressed through the squared eigenfunctions, is minimized by conjugate
gradients in \cite{Rohrl2005}.
A different route converts the spectra into Cauchy data for the
Gelfand--Levitan kernel and iterates on that instead \cite{RundellSacks1992}.
Our outer block is closest to \cite{LowePilantRundell1992}, which fits a
truncated Fourier expansion to two finite spectra, admits more measurements
than coefficients, and resolves the resulting over-determined system in least
squares. There the extra measurements absorb noise in the data, whereas here they leave part of the truncation mismatch in the residual. An inner--outer scheme with a different
decomposition is proposed in \cite{GaoChen2025}, whose outer iteration updates
an optimal discretization grid while the inner iteration solves for the
coefficients. All of these evaluate $\mathcal{F}$ through a discretized operator or integral
kernel at every step. Working in
the Neumann series of Bessel functions representation, the problem is reduced
directly to a system of linear algebraic equations, from whose solution vector
the potential and the boundary constants are recovered
\cite{KravchenkoTorba2021}.

\paragraph{Relation to neural network methods.}
Beyond the supervised learning approach of Section~\ref{sec:datadriven},
physics-informed networks have been applied to eigenvalue problems, but to
the direct problem: computing eigenpairs for a known coefficient
\cite{CornellQNM2022,JinQuantum2022}, including Sturm--Liouville problems in
inhomogeneous media \cite{ZhangZuZhang2024}. There $\lambda$ and $u$ are
joint unknowns, and two difficulties follow from that freedom. The zero
function satisfies the equation for any $\lambda$, so the trivial solution
must be excluded, and nothing distinguishes one eigenpair from another, so
the optimizer may return the same mode twice or drift to the lowest one.
The remedies are an orthogonality penalty \cite{BenShaul2023,JinQuantum2022},
a Gram--Schmidt procedure applied to the Rayleigh quotient
\cite{RowanRayleigh2025}, a curriculum in the eigenvalue
\cite{KimCurriculum2026}, or a power-iteration-style alternation between
the eigenfunction and the eigenvalue \cite{YangPMNN2023}.

Variable projection has been applied to network training in
\cite{DongYang2022,Dus2026}, where a network is linear in its output-layer
parameters. A related construction is the biconvex reformulation of
\cite{BanderwaarGupta2025} for forward eigenvalue problems, which alternates
between the eigenvalue and the eigenfunction and leaves the hidden layers
untrained so that the eigenfunction block stays linear. Closest in intent is \cite{DongWang2023}, which separates unknown PDE parameters
from a random-weight network and recovers them by linear least squares, using
the fact that the parameters enter the equation linearly, while the hidden
weights of the network stay random and fixed. In the other works the
separability is architectural. A fixed basis has also been combined with a physics-informed network for
nonlinear diffusion equations in 
\cite{PangISPINN2026}, where the network learns only the coefficients of the solution.  

Open-source implementations for direct neural eigenvalue solvers sharing components with the present algorithm are available. Among them the orthogonality penalty \cite{JinQuantum2022}, the Adam and L-BFGS schedule \cite{YangDEPINN2023} and the alternating reformulation \cite{BanderwaarGupta2025}.

\paragraph{What is claimed.}
We are not aware of a physics-informed treatment of the inverse eigenvalue
problem, and this appears to be the first coupling of a neural eigenfunction
solve with the classical variable-projection methodology. 

Two features
distinguish it from the work above. No discrete eigenproblem is formed at any
stage, and the separability comes from the physics alone, with no frozen
network weights. Thus the networks may be trained in full and the normalization
\eqref{eq:normalise} remains compatible with the construction, whereas it would destroy the linearity in the output-layer parameters that the biconvex reformulation of \cite{BanderwaarGupta2025} relies on. Neither of the difficulties described above arises here. The construction excludes the trivial solution, and no drift among
modes occurs, because the eigenvalues are data rather than unknowns.

Within a fixed truncation, every reconstruction in $V_K$, by any method, has error at least $\varepsilon_{\mathrm{ceil}}$
of \eqref{eq:ceiling} (Section~\ref{ssec:null}). This makes the ceiling, rather
than a particular solver, the natural reference for accuracy, and all
reconstructions are reported against it.

\section{Numerical results}
\label{sec:results}

In Section~\ref{ssec:mlp} we present the results of the supervised neural
network model. This shows what a learned inverse map achieves and where it
fails, and from that we select the three potentials on which the unsupervised
physics-informed method is tested in Section~\ref{ssec:vppinn}.

Both methods are reported with the same three accuracy measures: the
relative $L^2$ error, the RMSE, and the coefficient of determination
 $R^2$. All three require the true potential and are therefore available
only because the test cases are synthetic. For the individual
potentials (P1)--(P3) we additionally report $\eta$ of
\eqref{eq:eta}, which does not require the true potential. The physics-informed method is
additionally judged by its efficiency with respect to the information
ceiling \eqref{eq:ceiling},
\begin{equation}
  \mathrm{eff} \;=\; \frac{\lVert q_{\bm c}-q^{\dagger}\rVert_{L^2}}
                          {\lVert q_K^{\dagger}-q^{\dagger}\rVert_{L^2}} ,
  \label{eq:efficiency}
\end{equation}
which equals one when the reconstruction attains the information limit.
Since the ceiling is a property of the data, the efficiency separates a
failure of the method from a limitation of the data.

Both methods are run from five independent initialisations (seeds). The
supervised reconstructions vary across seeds and are reported as mean
 $\pm$ standard deviation. The accuracy metrics of the VP-PINN
method agree across seeds to very high precision, so
its tables and figures report means only. 

The VP-PINN runs were performed on a national HPC facility, on a
partitioned NVIDIA A100 GPU (a $20$\,GB MIG instance) with four CPU cores. The
supervised baseline was trained on a computer with NVIDIA RTX 4050 GPU. Code is written in Python, with TensorFlow and Keras for both methods. 

\subsection{The supervised neural network baseline}
\label{ssec:mlp}

The supervised (data-driven) NN model uses the settings of
Table~\ref{tab:hyperMLP}.

\begin{table}[htbp]
\centering
\caption{Settings for the supervised NN baseline.}
\label{tab:hyperMLP}
\small
\begin{tabular}{lll}
\toprule
architecture      & $2$ hidden layers ($64$, $128$ units), LeakyReLU ($\alpha{=}0.01$),
                    linear output, Glorot uniform init. & \\
input             & $10$ eigenvalues ($5$ DD $+$ $5$
                    DN), standardized & \\
output            & potential on $M=51$ grid points, standardized & \\
parameters        & $15603$ & \\
loss              & mean squared error, on standardized targets &
                    Eq.~\eqref{eq:erm} \\
regularization    & $L_2$ weight penalty, $\lambda_{L_2}=2\times10^{-4}$,
                    on both hidden layers & \\
optimizer         & Adam, learning rate $10^{-4}$, batch size $32$ & \\
training          & up to $2000$ epochs, early stopping on validation loss
                    (patience $100$) & \\
data split        & $80\%/10\%/10\%$ for train/validation/test, fixed across seeds & \\
seeds             & $5$ independent initializations & \\
\bottomrule
\end{tabular}
\end{table}

\subsubsection{Data and results}
\label{ssec:mlpsetup}

We consider the potentials $q(x),\ x\in(0,1),$ of the three-parameter families,
\begin{equation}
  a\sin(bx)+c, \qquad a\,e^{bx}+c, \qquad ax^{2}+bx+c,
  \label{eq:families}
\end{equation}
with coefficients drawn uniformly from the ranges of Table~\ref{tab:ranges}.
Each family contributes $1000$ in-distribution samples and $200$
out-of-distribution ones, the latter created from ranges outside the former
in every parameter, with the functional forms unchanged. For every sample the
direct problem was solved with \textsc{Matslise} \cite{LedouxMatslise2005} for
the five lowest DD and five lowest DN eigenvalues, and
the potential recorded on a grid of $M=51$ points. Generating the
in-distribution data therefore required $3000$ solutions of the direct problem, and $600$ solutions for the out-of-distribution ones.

The $3000$ in-distribution pairs were randomly split into $2400/300/300$ for
training, validation and testing. A neural network $\mathcal{G}:\R^{10}\to\R^{51}$
(Table~\ref{tab:hyperMLP}) was fitted to the training pairs by least squares
\eqref{eq:erm}. All errors are computed in physical units.

\begin{table}[htbp]
\centering
\caption{Coefficient ranges. }
\label{tab:ranges}
\small
\begin{tabular}{lccc}
\toprule
family & $a$ & $b$ & $c$ \\
\midrule
\multicolumn{4}{l}{\emph{in-distribution}} \\
$a\sin(bx)+c$ & $[-6,6]$ & $[-6,6]$ & $[-3,3]$ \\
$a\,e^{bx}+c$ & $[-4,4]$ & $[-1,1]$ & $[-3,3]$ \\
$ax^{2}+bx+c$ & $[-3,3]$ & $[-3,3]$ & $[-3,3]$ \\
\midrule
\multicolumn{4}{l}{\emph{out-of-distribution}} \\
$a\sin(bx)+c$ & $\pm[7,9]$ & $\pm[7,9]$ & $\pm[4,5]$ \\
$a\,e^{bx}+c$ & $\pm[4,6]$ & $\pm[1,2]$ & $\pm[4,5]$ \\
$ax^{2}+bx+c$ & $\pm[4,6]$ & $\pm[4,6]$ & $\pm[4,6]$ \\
\bottomrule
\end{tabular}
\end{table}

\begin{figure}[htbp]
\centering
 \includegraphics[width=0.6\textwidth]{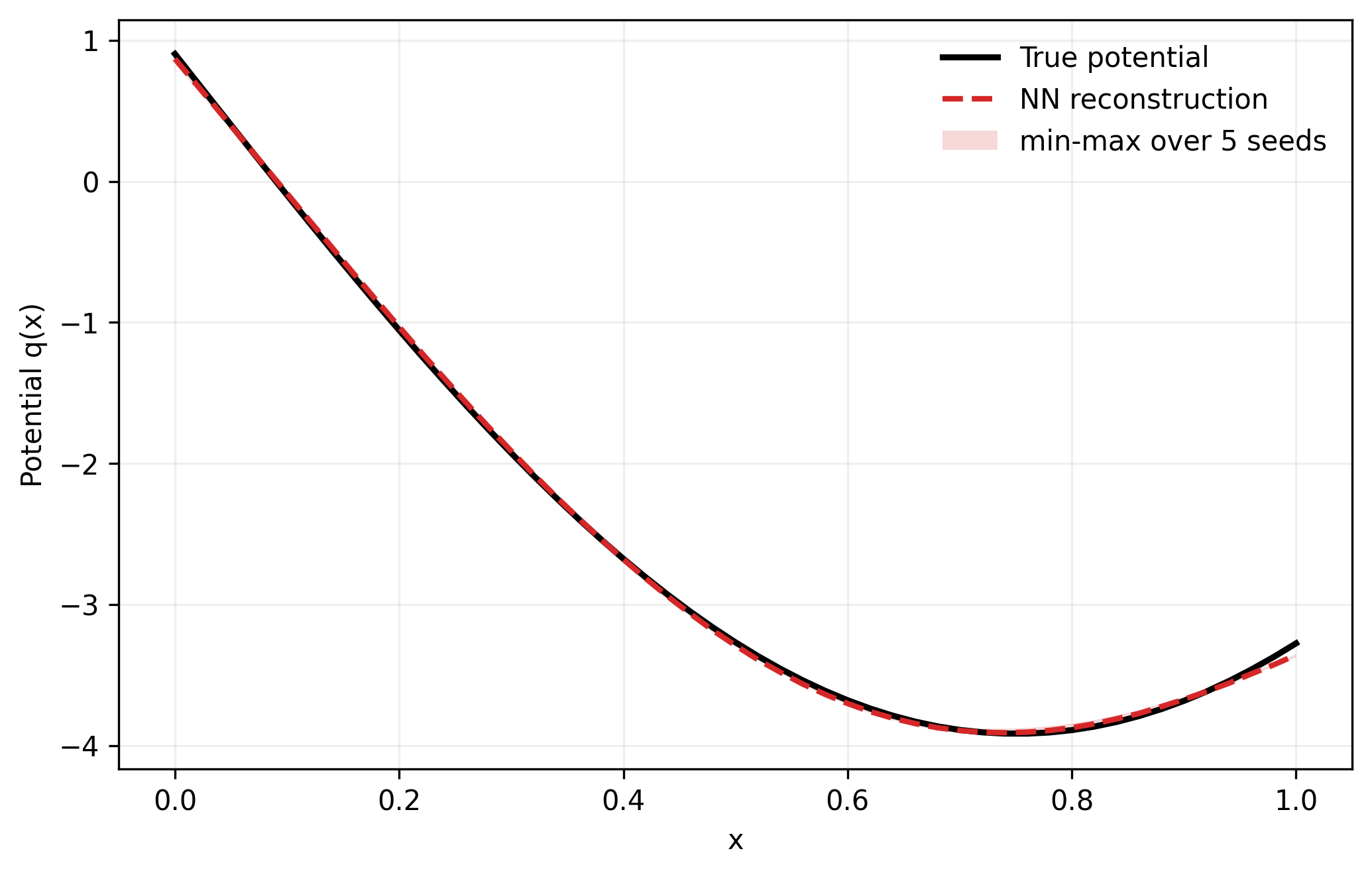}
\caption{Supervised reconstruction of a potential inside the training
range.}
\label{fig:mlp-in}
\end{figure}

\begin{figure}[htbp]
\centering
\includegraphics[width=0.6\textwidth]{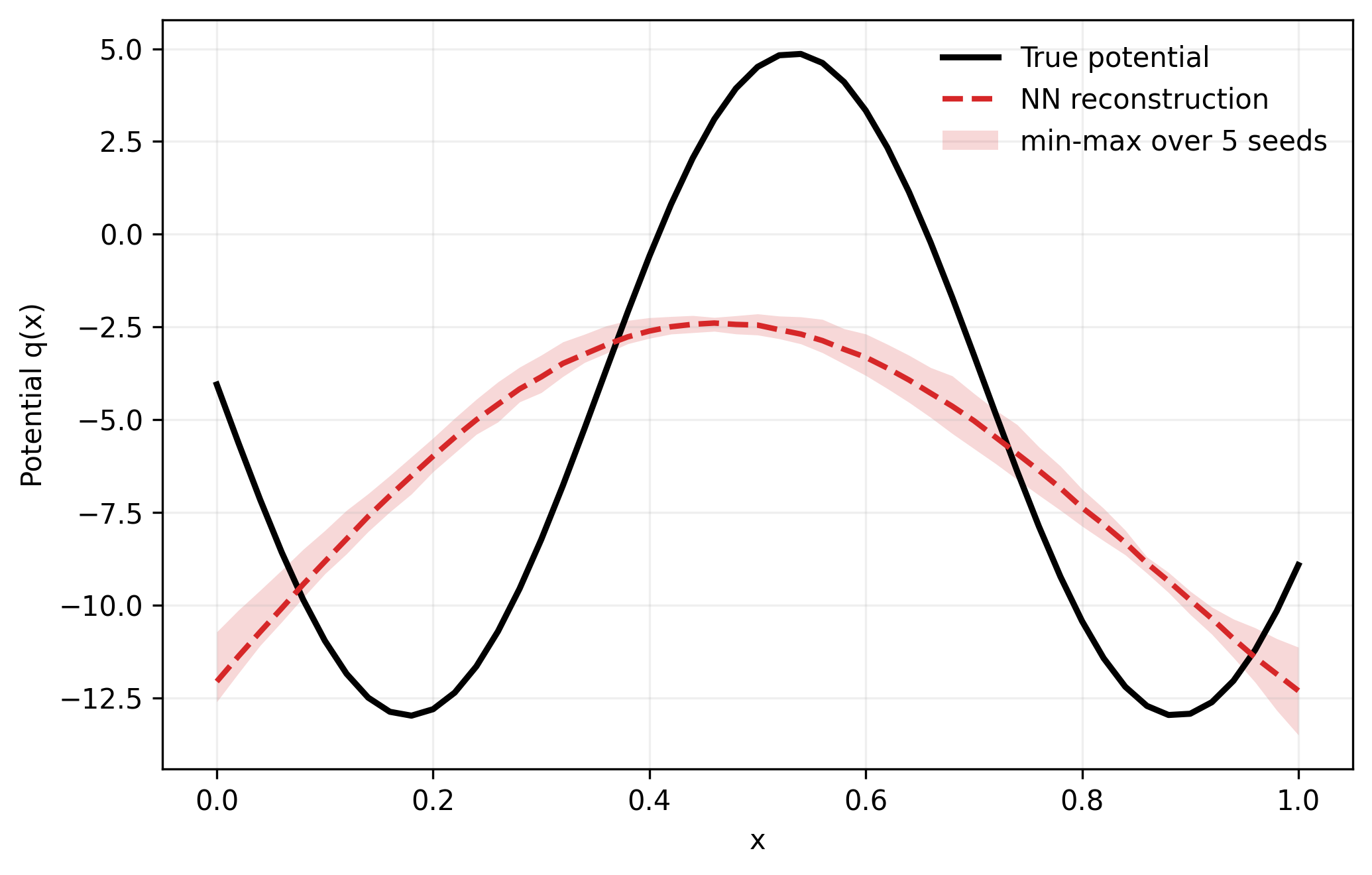}
\caption{Supervised reconstruction of a potential outside the training
range, problem (P1).}
\label{fig:mlp-ood}
\end{figure}

Inside the training range the fit is excellent, as presented in Table~\ref{tab:ood}.  Each metric is evaluated on every potential of a set and the
median is taken. 
The trained model is also evaluated on the out-of-distribution potentials.
The degradation is substantial and
ordered by family: the sinusoidal set is the most difficult, the exponential
set is intermediate, and the polynomial set is the least affected.
Figures~\ref{fig:mlp-in} and \ref{fig:mlp-ood} contrast a reconstruction of
each kind.

\begin{table}[htbp]
\centering
\caption{Performance of the supervised network inside and outside the range of
its training data.}
\label{tab:ood}
\small
\begin{tabular}{lrrr}
\toprule
set & median rel.\ $L^2$ & median RMSE & median $R^2$ \\
\midrule
in-distribution test
  & $0.00586\pm0.00018$
  & $0.01259\pm0.00096$
  & $0.99930\pm0.00004$ \\
\midrule
out-of-distribution, sine
  & $0.45871\pm0.01573$
  & $3.29326\pm0.09049$
  & $0.63404\pm0.02799$ \\
out-of-distribution, exp
  & $0.07574\pm0.00663$
  & $0.52231\pm0.05960$
  & $0.92600\pm0.01609$ \\
out-of-distribution, poly
  & $0.01948\pm0.00318$
  & $0.10640\pm0.01232$
  & $0.99289\pm0.00044$ \\
\bottomrule
\end{tabular}
\end{table}

\subsubsection{Out-of-distribution behaviour and the selected potentials}
\label{ssec:whyfail}

The out-of-distribution potentials belong to the same three families as the training
data and differ only in their coefficients, so the model is in general capable
of representing them. The failure is one of coverage, not of expressiveness, as discussed in Section~\ref{ssec:ood}. 

Within each potential family, the reconstructions are ranked by their
mean RMSE over the five runs. We select the case with the largest RMSE from each family:
\begin{align}
  \text{(P1)}\quad q(x) &= -8.928193\,\sin(8.848581\,x) - 4.049404,
    \label{eq:P1}\\
  \text{(P2)}\quad q(x) &= \phantom{-}5.924356\,\exp(1.995389\,x) - 4.239764,
    \label{eq:P2}\\
  \text{(P3)}\quad q(x) &= \phantom{-}5.998341\, x^{2} + 5.373804\, x + 5.847993.
    \label{eq:P3}
\end{align} 

The
results for these three specific potentials are given in
Table~\ref{tab:etaMLP} and the reconstruction of (P1) is presented in Figure~\ref{fig:mlp-ood}. As shown, the supervised reconstructions match the true potential poorly. 

\begin{table}[htbp]
\centering
\caption{Performance of the supervised network in the three selected out-of-distribution potentials.}
\label{tab:etaMLP}
\small
\begin{tabular}{lrrrr}
\toprule
 & rel.\ $L^2$ & RMSE & $R^2$ & $\eta$ \\
\midrule
(P1) sine
  & $0.5413\pm0.0174$ & $4.6178\pm0.1481$
  & $0.4360\pm0.0362$ & $2.7965\pm0.0933$ \\
(P2) exp
  & $0.3553\pm0.0214$ & $6.4927\pm0.3908$
  & $0.6373\pm0.0437$ & $6.9399\pm0.2358$ \\
(P3) poly
  & $0.0920\pm0.0043$ & $1.0194\pm0.0474$
  & $0.9089\pm0.0086$ & $2.6058\pm0.1073$ \\
\bottomrule
\end{tabular}
\end{table}

Solving the direct problem for each reconstruction and comparing with the
spectrum it was given yields the spectral residual \eqref{eq:eta}. Evaluated at
the true potentials, the same direct solver returns values many orders of
magnitude smaller than those of Table~\ref{tab:etaMLP}, so the solver
accuracy does not obscure the comparison. None of the three reconstructions
reproduces the spectrum it was given. The polynomial case is instructive. Its relative $L^{2}$ error is the
smallest of the three, but its $\eta$ is comparable to that of the much
worse sinusoidal reconstruction. 
\subsection{The variable-projection physics-informed (VP-PINN) method}
\label{ssec:vppinn}

The method is applied to the three examples (P1)-(P3), given in \eqref{eq:P1}-\eqref{eq:P3}. They span very
different regimes: (P1) oscillates on $[0,1]$ and
takes values in $[-13.0,4.9]$. (P2) is positive and monotone on $[1.7,39.3]$.
(P3) is positive and mildly curved on $[5.9,17.2]$. Every run uses the settings of Table~\ref{tab:hyper}, which are identical across
all test problems and truncation orders. Nothing is tuned per problem. 

\begin{table}[htbp]
\centering
\caption{Settings for the VP-PINN, identical for all examples. The
eigenfunction networks are the trained objects of the inner block and the
potential is reconstructed in the outer block.}
\label{tab:hyper}
\small
\begin{tabular}{lll}
\toprule
\multicolumn{3}{l}{\textbf{Eigenfunction networks} (one per mode)} \\
\midrule
architecture      & $3$ hidden layers $\times\ 48$ units, $\tanh$, Glorot normal init. & \\
input features    & (DD): $\gamma^{\mathrm{DD}}$ with $s=12$,\ \
                    (DN): $\gamma^{\mathrm{DN}}$ with $s=12$, fixed &
                    Eq.~\eqref{eq:features} \\
output layer      & initialised $\mathcal{N}(0,0.01^2)$, zero bias &
                    starts at $u_i\approx\varphi_i$ \\
parameters        & $5425$ per (DD) net, $5377$ per (DN) net & \\
\midrule
\multicolumn{3}{l}{\textbf{Quadrature}} \\
\midrule
training grid     & $801$-node composite Simpson &
                    Eqs.~\eqref{eq:Lin},\eqref{eq:affine} \\
held-out set      & $800$ points, never trained on & Remark~\ref{rem:heldout} \\
\midrule
\multicolumn{3}{l}{\textbf{Inner block}} \\
\midrule
loss              & physics $+\ w_{\perp}\,$orthogonality, $w_{\perp}=10$ &
                    Eq.~\eqref{eq:Lin} \\
residual scaling  & none & Remark~\ref{rem:scaling} \\
curriculum        & $1500$ Adam epochs per mode, lr $5\times10^{-4}$ &
                    Section~\ref{ssec:optimisers}\\
per outer iter.   & $1500$ Adam epochs, lr $3\times10^{-4}$, then up to
                    $2000$ L-BFGS iterations & \\
gradient clipping & global norm $5.0$ & \\
\midrule
\multicolumn{3}{l}{\textbf{Outer block}} \\
\midrule
truncation        & $K=N-2$ or $K=N-1$&\\

outer iterations  & at most $15$ & \\
stopping          & $\norm{\bm c^{(t)}-\bm c^{(t-1)}}_2 < 10^{-6}$ &
                    Eq.~\eqref{eq:stopping}\\
polish            & $10$ further (L-BFGS, projection) steps &\\
\midrule
\multicolumn{3}{l}{\textbf{Evaluation only}} \\
\midrule
monitor solver    & finite differences, $2001$ nodes, corrected by
                    \eqref{eq:asymcorr} & not used for training \\
precision         & \texttt{float64}, deterministic ops, $5$ seeds & \\
\bottomrule
\end{tabular}
\end{table}

\subsubsection{Results}
\label{ssec:mainresults}

\begin{figure}[htbp]
\centering
\includegraphics[width=0.6\textwidth]{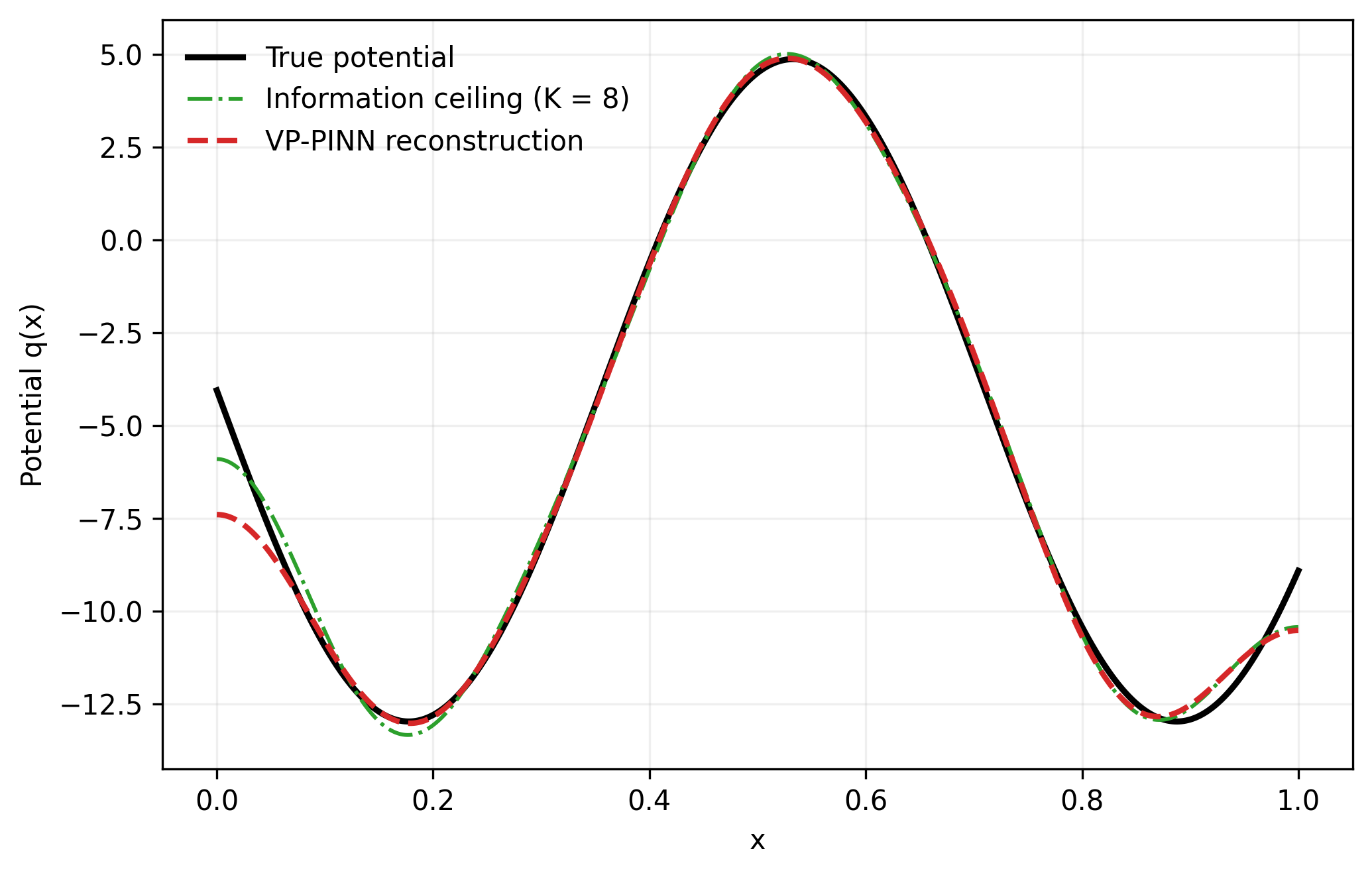}
\caption{Problem (P1): true potential, information ceiling for $K=8$, and
reconstruction using $N=10$ eigenvalues.}
\label{fig:P1}
\end{figure}

\begin{figure}[htbp]
\centering
\includegraphics[width=0.6\textwidth]{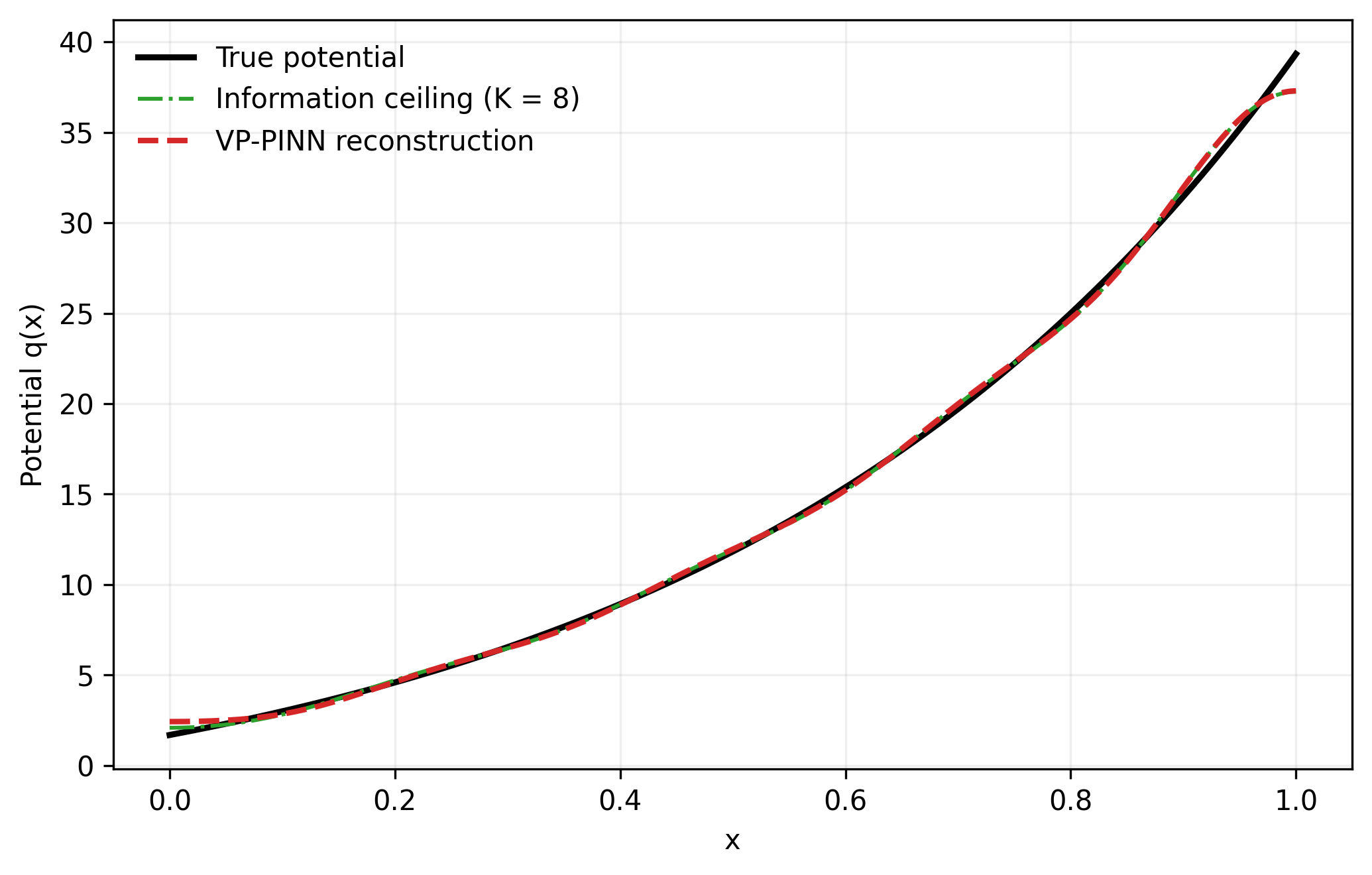}
\caption{Problem (P2): true potential, information ceiling for $K=8$, and
reconstruction using $N=10$ eigenvalues.}
\label{fig:P2}
\end{figure}

\begin{figure}[htbp]
\centering
\includegraphics[width=0.6\textwidth]{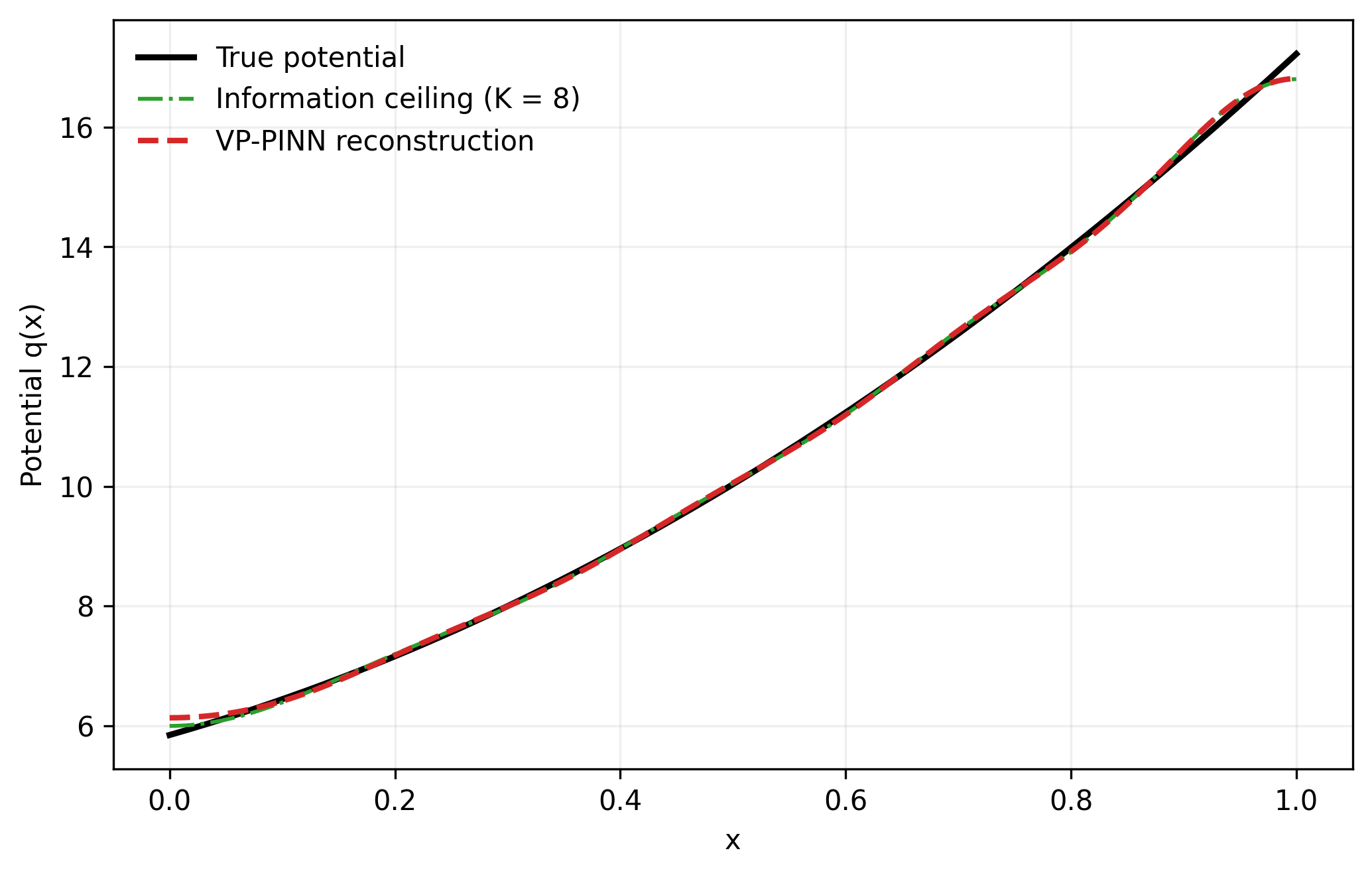}
\caption{Problem (P3): true potential, information ceiling for $K=8$, and
reconstruction using $N=10$ eigenvalues.}
\label{fig:P3}
\end{figure}

Table~\ref{tab:main} gives the reconstructions at $K=N-2=8$ against the
information ceiling \eqref{eq:ceiling} for the same $K$. The results are the mean over five initialisations and the standard deviation is below the last digit shown. Figures~\ref{fig:P1}--\ref{fig:P3} show the potentials.

\begin{table}[htbp]
\centering
\caption{Reconstruction from $N=10$ eigenvalues at $K=N-2=8$.}
\label{tab:main}
\small
\begin{tabular}{llrrrrr}
\toprule
 & & rel.\ $L^2$ & RMSE & $R^2$ & efficiency & $\eta$ \\
\midrule
\multirow{2}{*}{(P1)} & ceiling & 0.0387 & 0.3360 & 0.99706 & --- & --- \\
                      & VP-PINN & 0.0574 & 0.4987 & 0.99353 & 1.48 & 0.103 \\
\cmidrule(l){2-7}
\multirow{2}{*}{(P2)} & ceiling & 0.0165 & 0.3012 & 0.99919 & --- & --- \\
                      & VP-PINN & 0.0172 & 0.3133 & 0.99912 & 1.04 & 0.133 \\
\cmidrule(l){2-7}
\multirow{2}{*}{(P3)} & ceiling & 0.0057 & 0.0641 & 0.99963 & --- & --- \\
                      & VP-PINN & 0.0065 & 0.0722 & 0.99953 & 1.13 & 0.028 \\
\bottomrule
\end{tabular}
\end{table}

The efficiency of \eqref{eq:efficiency} stays close to one on all three
problems, so the reconstructions lie within a small
multiple of the best any method could extract from these data and truncation
without prior information about the potential. Since the three potentials
were selected as the most difficult out-of-distribution cases for the
supervised map, the comparison with
Table~\ref{tab:etaMLP} is a comparison in the regime where the
supervised method is expected to fail, not a verdict on it. The supervised method is fast at inference and reliable
where its training data cover the input data. The VP-PINN
method needs no prior knowledge of the regime and remains reliable
outside it, at higher computational cost.

The values of $\eta$ in Table~\ref{tab:main} may be compared to those of
Table~\ref{tab:etaMLP}, computed on the same given eigenvalues. The
supervised reconstructions give much larger values of $\eta$ than the
VP-PINN reconstructions. The practical point is different. Since $\eta$ requires no
knowledge of the true potential, a practitioner holding only the
measured spectrum could have detected, from this metric alone, that the
supervised reconstructions are inconsistent with their own spectra.

\subsubsection{Choice of the truncation order and the residual error}
\label{ssec:Kablation}

In Section~\ref{ssec:truncation} we studied the truncation $K=N-2$ against the square case $K=N-1$. Table~\ref{tab:Kablation} reports the corresponding results. The over-determined truncation gives the better
efficiency \eqref{eq:efficiency} on all three problems. 

\begin{table}[htbp]
\centering
\caption{Truncation order at $N=10$.}
\label{tab:Kablation}
\small
\begin{tabular}{lrrrrrrrr}
\toprule
 & \multicolumn{4}{c}{$K=N-1=9$} & \multicolumn{4}{c}{$K=N-2=8$} \\
\cmidrule(lr){2-5}\cmidrule(lr){6-9}
 & ceiling & rel.\ $L^2$ & eff. & $\eta$
 & ceiling & rel.\ $L^2$ & eff. & $\eta$ \\
\midrule
(P1) & 0.0386 & 0.0897 & 2.32 & $3\times10^{-6}$
     & 0.0387 & 0.0574 & 1.48 & $1.0\times10^{-1}$ \\
(P2) & 0.0134 & 0.0192 & 1.43 & $1\times10^{-5}$
     & 0.0165 & 0.0172 & 1.04 & $1.3\times10^{-1}$ \\
(P3) & 0.0044 & 0.0062 & 1.39 & $1\times10^{-6}$
     & 0.0057 & 0.0065 & 1.13 & $2.8\times10^{-2}$ \\
\bottomrule
\end{tabular}
\end{table}

The mechanism is visible in the spectral residual. At $K=N-1$ the
system is square, so its range is all of $\R^{N}$, nothing can be left
unfitted, and $\eta$ falls to $10^{-6}$--$10^{-5}$. The data have been
interpolated as exactly as the data and solver permit. By
\eqref{eq:lssplit} the whole of the model error must then be absorbed
into $\bm c$. Exact interpolation of data the truncated model cannot
represent is not a success but a consequence of model degradation.

The absorption is quantified by the bound \eqref{eq:amplification} of Proposition~\ref{prop:lserror}, evaluated with the quantities
\[
  \lVert\bm c-\bm c^{\dagger}\rVert \;\le\;
  \frac{\sqrt{\delta^{2}-\eta^{2}}}{\sigma_{\min}(J)} .
  \]
Table~\ref{tab:decomposition} evaluates both sides for all experiments. The ratio is $\lVert\bm c-\bm c^{\dagger}\rVert$ divided by the
bound, evaluated at the final iterate, where $\sigma_{\min}(J)$ is the
smallest singular value of the assembled matrix.

\begin{table}[htbp]
\centering
\caption{Model error and its amplification.}
\label{tab:decomposition}
\small
\begin{tabular}{llrrrrrr}
\toprule
 & $K$ & $\delta$ & $\eta$ & $\sigma_{\min}(J)$ & bound
 & $\lVert\bm c-\bm c^{\dagger}\rVert_2$ & ratio \\
\midrule
(P1) & 9  & 0.1626 & $3\times10^{-6}$ & 0.1597 & 1.0179 & 0.9668 & 0.95 \\
(P2) & 9  & 0.0638 & $1\times10^{-5}$ & 0.0992 & 0.6431 & 0.3449 & 0.54 \\
(P3) & 9  & 0.0113 & $1\times10^{-6}$ & 0.1619 & 0.0698 & 0.0660 & 0.95 \\
\midrule
(P1) & 8  & 0.1635 & 0.103 & 0.2242 & 0.5683 & 0.5060 & 0.89 \\
(P2) & 8  & 0.1364 & 0.133 & 0.0988 & 0.3133 & 0.1195 & 0.38 \\
(P3) & 8  & 0.0306 & 0.028 & 0.2233 & 0.0512 & 0.0457 & 0.89 \\
\bottomrule
\end{tabular}
\end{table}

The bound holds in all the examples tested. Both the bound and the realised
error $\lVert\bm c-\bm c^{\dagger}\rVert_2$ are smaller at $K=N-2$ than at
$K=N-1$ on all three problems, which confirms the analysis of
Section~\ref{ssec:truncation}.

\subsubsection{Conditioning}
\label{ssec:conditioning}

The outer solve is a linear system, and its solution error grows with
the conditioning of the matrix. We examine both the reference matrix
 $J_0$, which is available in closed form, and the matrix $J$ actually
inverted by the algorithm, assembled from the current eigenfunctions.

Table~\ref{tab:conditioning} presents $\kappa_2(J_0)$, the condition
number of the Jacobian at the free potential, at the sizes used. The
 $K=N$ case is obtained directly by Proposition~\ref{prop:svd}. The
others are computed numerically and have full column rank by
Proposition~\ref{pr:square}. At $K=N$ the matrix is rank deficient,
so its condition number is infinite and the truncation is excluded. The value shown for that row is computed over the nonzero
singular values only and is not comparable with the rows below. Among
the full-rank truncations, the square choice $K=N-1$ is the worse
conditioned, with $\sigma_{\min}$ smaller than at $K=N-2$.

\begin{table}[htbp]
\centering
\caption{The reference Jacobian $J_0$ at the zero potential: smallest
singular value and condition number $\kappa_2=\sigma_{\max}/\sigma_{\min}$.}
\label{tab:conditioning}
\small
\begin{tabular}{lrrr}
\toprule
 truncation $K$ & $\dim\ker J_0$ & $\sigma_{\min}$ & $\kappa_2(J_0)$ \\
\midrule
  $10$  & 1 & 0.5000 & \phantom{0}6.40 \\
  $9$        & 0 & 0.1564 & 20.45 \\
  $8$        & 0 & 0.2214 & 14.43 \\
\bottomrule
\end{tabular}
\end{table}

The matrix actually inverted is $J$, whose conditioning is potential
dependent. Table~\ref{tab:kappaJ} records $\kappa_2(J)$ over all outer steps
and initialisations. On (P1) and (P3) it stays within one unit of the
reference value, so the reference analysis describes the matrices actually
assembled. On (P2) it rises, because
$\sigma_{\min}(J)$ falls to about $0.099$ (Table~\ref{tab:decomposition}).

\begin{table}[htbp]
\centering
\caption{Observed range of $\kappa_2(J)$ over all outer steps.}
\label{tab:kappaJ}
\small
\begin{tabular}{llrr}
\toprule
 & truncation $K$& $\kappa_2(J_0)$ & $\kappa_2(J)$, observed range \\
\midrule
(P1) & 9  & 20.45 & 20.0--20.5 \\
(P2) & 9  & 20.45 & 19.8--32.5 \\
(P3) & 9  & 20.45 & 19.7--20.5 \\
\midrule
(P1) & 8  & 14.43 & 14.2--14.4 \\
(P2) & 8  & 14.43 & 14.4--32.5 \\
(P3) & 8  & 14.43 & 14.3--14.4 \\
\bottomrule
\end{tabular}
\end{table}

\subsubsection{Dependence on the number of eigenvalues}
\label{ssec:Nsweep}

\begin{figure}[htbp]
\centering
\includegraphics[width=0.6\textwidth]{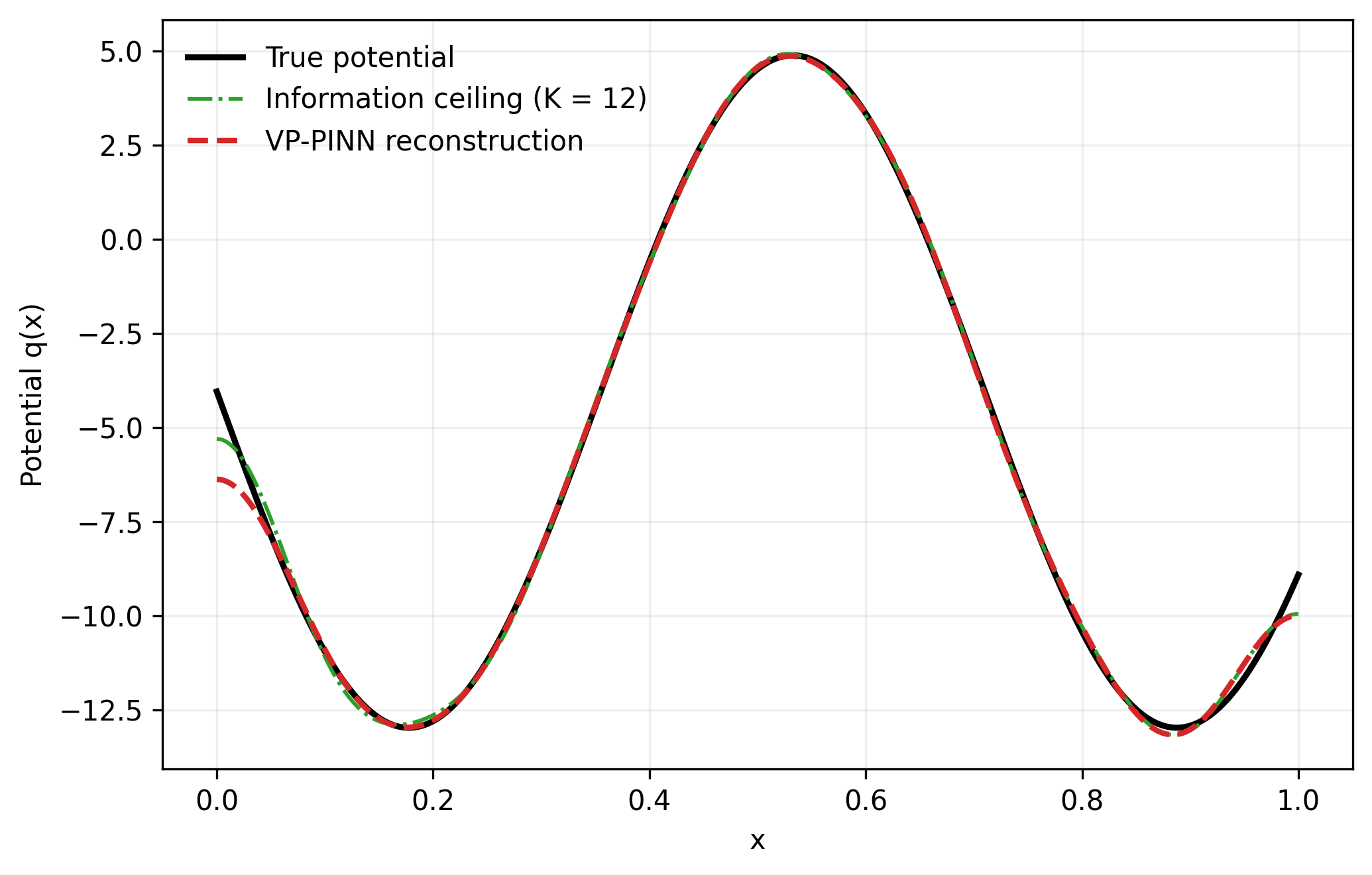}
\caption{Problem (P1) reconstructed from $N=14$ eigenvalues, against the $K=12$
information ceiling. Compare with Figure~\ref{fig:P1}.}
\label{fig:P1N14}
\end{figure}

The information ceiling \eqref{eq:ceiling} is the tail of the cosine
series of the true potential, so adding eigenvalues is expected to lower the
ceiling, the model error and the reconstruction error together. We
test this on (P1) with $N_{\mathrm{DD}}=N_{\mathrm{DN}}=7$, so $N=14$ and $K=12$, with every setting of Table~\ref{tab:hyper} unchanged. The results are presented in Table~\ref{tab:Nsweep} and the reconstruction is shown in Figure~\ref{fig:P1N14}.

\begin{table}[htbp]
\centering
\caption{Problem (P1) with $N=10$ and $N=14$ eigenvalues, $K=N-2$ throughout.}
\label{tab:Nsweep}
\small
\begin{tabular}{rrrrrr}
\toprule
 $N$ & $K$ & ceiling & rel.\ $L^2$ & efficiency & $\delta$ \\
\midrule
10 & 8  & 0.0387 & 0.0574 & 1.48 & 0.1635 \\
14 & 12 & 0.0218 & 0.0332 & 1.53 & 0.0797 \\
\bottomrule
\end{tabular}
\end{table}

The additional cosine modes lower the ceiling, and with it the model
error and the reconstruction error. The efficiency is
essentially unchanged, so the overhead above the information limit
does not grow with $N$.

\subsubsection{Robustness to noise in the data}
\label{ssec:noise}

All results so far use exact spectra. We close the study by perturbing
the data of problem (P1) at $K=N-2$, adding to each of the ten
eigenvalues an independent Gaussian error of standard deviation
 $\sigma\in\{ 0.05, 0.2, 0.5\}$, for both eigenvalue families. The noise is absolute, the same
for all eigenvalues, matching the unweighted least-squares problem of
the outer block. 

\begin{figure}[htbp]
\centering
\includegraphics[width=0.6\textwidth]{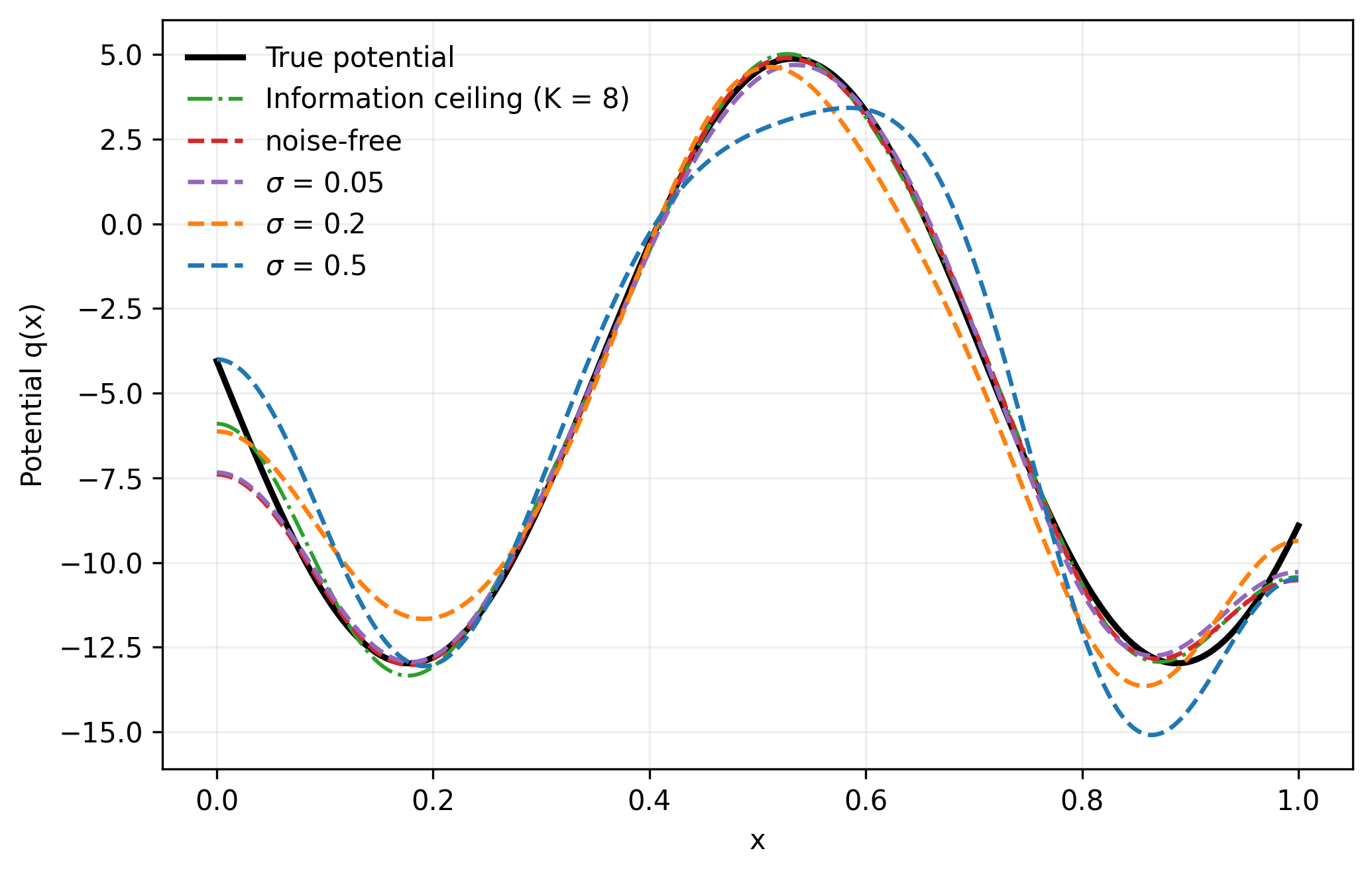}
\caption{Problem (P1) reconstructions from noisy data.}
\label{fig:noise}
\end{figure}

\begin{table}[htbp]
\centering
\caption{Problem (P1) at $K=N-2=8$, with noisy spectra.}
\label{tab:noise}
\small
\begin{tabular}{lrrrr}
\toprule
 $\sigma$ & rel.\ $L^2$ & RMSE & $\eta$ & $\eta_{\mathrm{true}}$ \\
\midrule
 $0$    &  0.0574 & 0.4987 & 0.103 & 0.103 \\
 $0.05$ &  0.0598 & 0.5177 & 0.065 & 0.155 \\
 $0.2$  &  0.1154 & 0.9889 & 0.151 & 0.645 \\
 $0.5$  &  0.1588 & 1.3596 & 0.146 & 0.968 \\
\bottomrule
\end{tabular}
\end{table}
Table~\ref{tab:noise} includes the results. The reconstruction is almost unchanged at $\sigma=0.05$. Beyond that scale the error grows
steadily and almost triples at $\sigma=0.5$. 
The spectral residual $\eta$, evaluated against the noisy spectra the
method was given, stays of the same size as in the noise-free run at
every level. The method therefore fits the noisy data as well as
it fitted the exact ones. The same reconstructions, evaluated against
the exact spectra instead, give the column $\eta_{\mathrm{true}}$, which grows noticeably with $\sigma$. The noise is therefore absorbed
into the coefficients rather than left in the residual, and the price
of that absorption appears when the reconstruction is judged
against the true spectra. Figure~\ref{fig:noise} shows
the noisy reconstructions departing progressively from the noise-free
one as $\sigma$ increases.

\subsubsection{Verification and cost}
\label{ssec:cost}

\paragraph{Eigenfunctions.}
The variable projection is exact only to the extent that the networks
represent the eigenfunctions of the current potential. Over all modes and all examples, the
largest relative $L^2$ error for the eigenfunctions measured against the eigenfunctions of the true potential
$q^{\dagger}$, is $1.5\times10^{-3}$. By
Lemma~\ref{lem:stationarity} the induced error in the Rayleigh
quotient is of second order, well below the model error that limits
the reconstruction. Freezing the $u_i$ is not the factor that limits the result. 

\paragraph{Held-out residual.}
The held-out residual of Remark~\ref{rem:heldout} stays close to the training
residual throughout every run, when evaluated at the same potential. The two
decrease together over the outer iteration, and at the final iterate the
held-out value lies between $1.3$ and $1.5$ times the training loss, so the
networks solve the differential equation and do not merely interpolate the
quadrature nodes.

\paragraph{Cost.}
Table~\ref{tab:cost} reports the cost. The alternation takes between $7$ and $15$ steps (cap). Each step carries the fixed optimiser budget of Table~\ref{tab:hyper}. That is 
$1500$ Adam epochs followed by up to $2000$ L-BFGS iterations on the network
parameters, so the work in the alternation is proportional to the step count. The cost is dominated entirely by the inner solves, the outer step being the single dense solve of Section~\ref{ssec:outer}. Wall times lie between $2.2$ and $5.5$ hours per initialisation on the GPU.

We emphasise that the optimiser budget was chosen conservatively and was not tuned for speed.
The spectral residual is in fact already close to its final value after the first few
outer steps in most runs, and the remaining iterations, together with the
polish stage, refine the inner loss slightly. A substantially
smaller budget, in the curriculum and the L-BFGS iterations, would
likely reach the same fixed point at a fraction of the cost. This was
not explored systematically, since the aim here was accuracy rather than
speed, and the same settings are reused across all configurations. We report the cost for transparency. The computational cost is the weak point of the method, since
every outer step requires the eigenfunctions to be retrained, where a classical
scheme would call a faster eigensolver instead.

\begin{table}[htbp]
\centering
\caption{Cost per initialisation. Wall times are means $\pm$ standard deviations.}
\label{tab:cost}
\small
\begin{tabular}{llcc}
\toprule
 & truncation $K$ & alternation steps & wall time (s) \\
\midrule
(P1) & 9  & 7--10 & $\phantom{0}9037\pm\phantom{0}663$ \\
(P2) & 9  & $15$ (cap) & $13062\pm\phantom{000}27$ \\
(P3) & 9  & 7--12  & $\phantom{0}9505\pm1383$ \\
\midrule
(P1) & 8  & $15$ (cap) & $13033\pm\phantom{000}38$ \\
(P2) & 8  & $15$ (cap) & $12864\pm\phantom{000}39$ \\
(P3) & 8  & 8--12  & $\phantom{0}10165\pm\phantom{0}1010$ \\
\midrule
(P1), $N=14$ & 12 & 7--15 & $16104\pm3436$ \\
\bottomrule
\end{tabular}
\end{table}

\paragraph{Reproducibility.}
The only stochastic ingredient is the initialisation of the network weights.
The spectra, quadrature grid, held-out points and trial solutions are
deterministic. Every reconstruction accuracy agrees across the five
initialisations to six significant digits, and the largest pointwise spread
of the reconstructed potential is orders of magnitude below the range of the
potential itself.  Only the cost varies noticeably, through the step counts and wall times of
Table~\ref{tab:cost}.


\section{Summary and future work}
\label{sec:summary}

We compared two neural network approaches for the inverse Sturm--Liouville problem with
two finite spectra, specifically the lowest five Dirichlet--Dirichlet
and Dirichlet--Neumann eigenvalues. The supervised method, used as a baseline, learns the
inverse map from simulated spectra and reconstructs well inside the
distribution of its training data, but may fail outside it. The
VP-PINN method needs no training data at
all. The potential is expanded in the cosine basis, so that each measured
eigenvalue depends on a single coefficient to leading order. The
eigenfunctions are represented by neural networks that satisfy the
boundary conditions exactly, and the alternation of the two blocks solves the forward
problem by training and the inverse problem by a single linear
least-squares step, which is an inexact Gauss--Newton update for the
nonlinear problem. On the three example potentials tested, the VP-PINN method recovers
the potential with high accuracy, at an efficiency within a small
multiple of the best any prior-free method can extract from these data, at the truncations used. We also studied the dependence on the truncation order, the number of eigenvalues and the presence of noise in the data. 

The theoretical analysis developed for the variable-projection method has the following purposes. The inner minimum equals the squared spectral residual up to the network
approximation error, which justifies the alternation. The singular values and kernel of the reference Jacobian, available in
closed form, fix the truncation order, which prefers a failure of
surjectivity to a failure of injectivity. The information ceiling, the tail
of the cosine series of the true potential, quantifies the accuracy any method
without prior information can attain from the given data. 
The analysis of the projection step shows that the truncation mismatch
is divided orthogonally into a part left in the residual and a part
absorbed into the coefficients, which determines the coefficient error.
Both effects are confirmed numerically in every configuration tested.

The main weakness of our approach, shared with physics-informed methods generally \cite{BanderwaarGupta2025}, is the wall time. The method is slower than a classical eigensolver-driven Newton scheme. What the method offers in exchange is that no discrete eigenproblem is formed
and no training set is generated. It also opens a path to inverse-eigenvalue methodologies beyond the
classical schemes.

Future work could include the following ideas. Higher dimensions are the most
natural extension, and the setting where the present methodology has most to
offer, since the discrete eigenproblem that the classical schemes form at every
iteration \cite{AcetoGhelardoniMagherini2012} is cheap in one dimension but not
beyond it. Algorithm~\ref{alg:vppinn} is not tied to one space variable, though the cosine coordinates
and the theory behind them would have to be replaced. Discontinuous potentials are a second direction. The cosine
expansion of a piecewise-defined potential converges slowly, and whether
the alternating scheme tolerates such data is an open question. Other
boundary-condition families are a third direction. The method may extend, but the one-to-one dependence of each
eigenvalue on a single cosine coefficient, which is what makes two
spectra sufficient, is specific to the Dirichlet--Dirichlet and
Dirichlet--Neumann pair.
Going beyond self-adjointness is another direction. For complex-valued
potentials the operator is non-self-adjoint, and the inverse problem is solved numerically by methods like, e.g., \cite{KravchenkoComplex}. Additionally, the non-self-adjoint spherically symmetric transmission
eigenvalue problems can be written in Sturm--Liouville form \cite{PallikarakisReview2024, PallikarakisML2024}. Whether the
variable-projection scheme transfers there, where the spectral theory supporting the present
analysis is no longer available, is the question we find most interesting.

\section*{Data availability}
The data and scripts will be available on acceptance at
\url{https://github.com/npallikarakis/VP-PINN-inverse-Sturm-Liouville}.

\section*{Acknowledgments}
This work was supported by computational time granted to the author from the National Infrastructures for Research and Technology S.A. (GRNET S.A.) in the National HPC facility—ARIS under the project ‘Deep Learning for Applied Inverse Problems’ (Deep-AIP). 

The author would like to thank Vladislav Kravchenko for reading the manuscript and providing valuable comments.

\section*{Conflict of interest}
The author declares no conflict of interest.



\begin{thebibliography}{99}

\bibitem{AcetoGhelardoniMagherini2012}
L.~Aceto, P.~Ghelardoni and C.~Magherini,
\newblock Boundary value methods for the reconstruction of Sturm--Liouville
  potentials,
\newblock \emph{Applied Mathematics and Computation}, 219 (2012), 2960--2974.


\bibitem{AndrewTwoSpectra2006}
A.~L. Andrew,
\newblock Computing Sturm--Liouville potentials from two spectra,
\newblock \emph{Inverse Problems}, 22 (2006), 2069--2081.

\bibitem{Andrew2017}
A.~L. Andrew,
\newblock Solving inverse Sturm--Liouville problems: theory and practice,
\newblock \emph{ANZIAM Journal}, 58 (2017), C124--C136.


\bibitem{ArridgeActa2019}
S.~Arridge, P.~Maass, O.~\"Oktem and C.-B. Sch\"onlieb,
\newblock Solving inverse problems using data-driven models,
\newblock \emph{Acta Numerica}, 28 (2019), 1--174.

\bibitem{BanderwaarGupta2025}
A.~S. Banderwaar and A.~Gupta,
\newblock Fast PINN eigensolvers via biconvex reformulation,
\newblock in \emph{NeurIPS 2025 Workshop on Machine Learning and the Physical Sciences}, 2025; arXiv:2511.00792. \newblock Code at \url{https://github.com/NeurIPS-ML4PS-2025/PINN_ACS_CODES}.

\bibitem{BenShaul2023}
I.~Ben-Shaul, L.~Bar, D.~Fishelov and N.~Sochen,
\newblock Deep learning solution of the eigenvalue problem for differential
  operators,
\newblock \emph{Neural Computation}, 35 (2023), no.~6, 1100--1134.

\bibitem{Bengio2009}
Y.~Bengio, J.~Louradour, R.~Collobert and J.~Weston,
\newblock Curriculum learning,
\newblock in \emph{International Conference on Machine Learning}, 2009,
  41--48.

\bibitem{Borg1946}
G.~Borg,
\newblock Eine Umkehrung der Sturm--Liouvilleschen Eigenwertaufgabe,
\newblock \emph{Acta Mathematica}, 78 (1946), 1--96.

\bibitem{ByrdLBFGSB1995}
R.~H. Byrd, P.~Lu, J.~Nocedal and C.~Zhu,
\newblock A limited memory algorithm for bound constrained optimization,
\newblock \emph{SIAM Journal on Scientific Computing}, 16 (1995), 1190--1208.

\bibitem{CornellQNM2022}
A.~S. Cornell, A.~Ncube and G.~Harmsen,
\newblock Using physics-informed neural networks to compute quasinormal modes,
\newblock \emph{Physical Review D}, 106 (2022), 124047.

\bibitem{CourantHilbert1953}
R.~Courant and D.~Hilbert,
\newblock \emph{Methods of Mathematical Physics}, Vol.~I,
\newblock Interscience Publishers, New York, 1953.

\bibitem{Davies1995}
E.~B. Davies,
\newblock \emph{Spectral Theory and Differential Operators},
\newblock Cambridge Studies in Advanced Mathematics 42, Cambridge University
  Press, Cambridge, 1995.

\bibitem{DongWang2023}
S.~Dong and Y.~Wang,
\newblock A method for computing inverse parametric PDE problems with
  random-weight neural networks,
\newblock \emph{Journal of Computational Physics}, 489 (2023), 112263.


\bibitem{DongYang2022}
S.~Dong and J.~Yang,
\newblock Numerical approximation of partial differential equations by a
  variable projection method with artificial neural networks,
\newblock \emph{Computer Methods in Applied Mechanics and Engineering}, 398
  (2022), 115284.

\bibitem{Dus2026}
M.~Dus,
\newblock Grassmannian geometry and global convergence of variable projection
  for neural networks,
\newblock preprint, 2026; arXiv:2601.22897.

\bibitem{GaoChen2025}
Q.~Gao and M.~Chen,
\newblock An inner--outer iterative method for inverse Sturm--Liouville
  problems,
\newblock \emph{Journal of Computational and Applied Mathematics}, 463 (2025),
  116514.

\bibitem{GaoBVM2014}
Q.~Gao, X.~Cheng and Z.~Huang,
\newblock On a boundary value method for computing Sturm--Liouville potentials
  from two spectra,
\newblock \emph{International Journal of Computer Mathematics}, 91 (2014),
  490--513.

\bibitem{GaoFuChen2023}
Q.~Gao, D.~Fu and M.~Chen,
\newblock Optimal grid method for the recovery of the potential from two
  spectra,
\newblock \emph{Computational and Applied Mathematics}, 42 (2023), 366.

\bibitem{Gladwell1986}
G.~M.~L. Gladwell,
\newblock \emph{Inverse Problems in Vibration},
\newblock Martinus Nijhoff Publishers, Dordrecht, 1986.

\bibitem{GolubPereyra1973}
G.~H. Golub and V.~Pereyra,
\newblock The differentiation of pseudo-inverses and nonlinear least squares
  problems whose variables separate,
\newblock \emph{SIAM Journal on Numerical Analysis}, 10 (1973), 413--432.

\bibitem{Hald1978}
O.~H. Hald,
\newblock The inverse Sturm--Liouville problem with symmetric potentials,
\newblock \emph{Acta Mathematica}, 141 (1978), 263--291.

\bibitem{HaldRR1978}
O.~H. Hald,
\newblock The inverse Sturm--Liouville problem and the Rayleigh--Ritz method,
\newblock \emph{Mathematics of Computation}, 32 (1978), no.~143, 687--705.

\bibitem{HochstadtLieberman1978}
H.~Hochstadt and B.~Lieberman,
\newblock An inverse Sturm--Liouville problem with mixed given data,
\newblock \emph{SIAM Journal on Applied Mathematics}, 34 (1978), no.~4,
  676--686.

\bibitem{IgnatievYurko2008}
M.~Ignatiev and V.~Yurko,
\newblock Numerical methods for solving inverse Sturm--Liouville problems,
\newblock \emph{Results in Mathematics}, 52 (2008), 63--74.

\bibitem{JiTikhonovPINN2025}
X.~Ji, Z.~Jiang, P.~Song and C.~Yuan,
\newblock Potential identification via Tikhonov-PINNs,
\newblock \emph{Inverse Problems}, 41 (2025), 115008.

\bibitem{JiangLiXu2021}
X.~Jiang, X.~Li and X.~Xu,
\newblock Numerical algorithms for inverse Sturm--Liouville problems,
\newblock \emph{Numerical Algorithms}, 89 (2022), 1287--1309.

\bibitem{JinQuantum2022}
H.~Jin, M.~Mattheakis and P.~Protopapas,
\newblock Physics-informed neural networks for quantum eigenvalue problems,
\newblock in \emph{International Joint Conference on Neural Networks (IJCNN)},
  IEEE, 2022, 1--8. 
\newblock Code at \url{https://github.com/henry1jin/quantumNN}.

\bibitem{kang2024ocs}
K.~Kang, A.~Setlur, C.~Tomlin and S.~Levine,
\newblock Deep neural networks tend to extrapolate predictably,
\newblock in \emph{International Conference on Learning Representations},
  2024.

\bibitem{KimCurriculum2026}
Y.~Kim, S.~Yoo, H.~Yoon and T.~Kim,
\newblock Utilizing curriculum learning for high-frequency eigenfunction
  discovery through a physics-informed neural network,
\newblock \emph{Journal of Computational Design and Engineering}, 13 (2026),
  no.~7, 1--19.

\bibitem{KingmaBa2015}
D.~P. Kingma and J.~Ba,
\newblock Adam: a method for stochastic optimization,
\newblock in \emph{International Conference on Learning Representations},
  2015.

\bibitem{KongZettl1996}
Q.~Kong and A.~Zettl,
\newblock Eigenvalues of regular Sturm--Liouville problems,
\newblock \emph{Journal of Differential Equations}, 131 (1996), no.~1, 1--19.

\bibitem{KravchenkoBook2020}
V.~V. Kravchenko,
\newblock \emph{Direct and Inverse Sturm--Liouville Problems: A Method of
  Solution},
\newblock Frontiers in Mathematics, Birkh\"auser, Cham, 2020.



\bibitem{KravchenkoComplex}
V.~V.~Kravchenko,
\newblock Reconstruction Techniques for Inverse Sturm--Liouville Problems With Complex Coefficients,
\newblock \emph{Mathematical Methods in the Applied Sciences},  48 (2025), no.~17, 15875--15889.


\bibitem{KNT2017AMC}
V.~V.~Kravchenko, L.~J.~Navarro and S.~M. Torba,
\newblock Representation of solutions to the one-dimensional {Schrödinger} equation in terms of {Neumann} series of {Bessel} functions,
\newblock \emph{Applied Mathematics and Computation},
314 (2017), 173--192.

\bibitem{KravchenkoTorba2021}
V.~V. Kravchenko and S.~M. Torba,
\newblock A direct method for solving inverse Sturm--Liouville problems,
\newblock \emph{Inverse Problems}, 37 (2021), 015015.



\bibitem{Krishnapriyan2021}
A.~S. Krishnapriyan, A.~Gholami, S.~Zhe, R.~M. Kirby and M.~W. Mahoney,
\newblock Characterizing possible failure modes in physics-informed neural
  networks,
\newblock in \emph{Advances in Neural Information Processing Systems}, 2021.

\bibitem{Lagaris1998}
I.~E. Lagaris, A.~Likas and D.~I. Fotiadis,
\newblock Artificial neural networks for solving ordinary and partial
  differential equations,
\newblock \emph{IEEE Transactions on Neural Networks}, 9 (1998), 987--1000.

\bibitem{Lantz2021}
V. Lantz, N. Abiri, G. Carlsson and M.-E. Pistol,
\newblock Deep learning for inverse problems in quantum mechanics,
\newblock \emph{International Journal of Quantum Chemistry}, 121 (2021),
  no.~9, e26599.

\bibitem{LedouxMatslise2005}
V.~Ledoux, M.~Van Daele and G.~Vanden Berghe,
\newblock \textsc{Matslise}: a \textsc{Matlab} package for the numerical
  solution of Sturm--Liouville and Schr\"odinger equations,
\newblock \emph{ACM Transactions on Mathematical Software}, 31 (2005),
  532--554. \newblock Code at \url{https://github.com/twist-numerical/matslise}.

\bibitem{LiuNocedal1989}
D.~C. Liu and J.~Nocedal,
\newblock On the limited memory BFGS method for large scale optimization,
\newblock \emph{Mathematical Programming}, 45 (1989), 503--528.

\bibitem{LowePilantRundell1992}
B.~D. Lowe, M.~Pilant and W.~Rundell,
\newblock The recovery of potentials from finite spectral data,
\newblock \emph{SIAM Journal on Mathematical Analysis}, 23 (1992), no.~2,
  482--504.

\bibitem{Mindrinos2025}
L.~Mindrinos, N.~Pallikarakis and N.~L. Tsitsas,
\newblock Inverse electromagnetic scattering for doubly-connected cylinders
  using convolutional neural networks,
\newblock \emph{Inverse Problems}, 42 (2026), no.~7, 075008.

\bibitem{NocedalWright2006}
J.~Nocedal and S.~J. Wright,
\newblock \emph{Numerical Optimization}, 2nd ed.,
\newblock Springer, New York, 2006.

\bibitem{OLearyRust2013}
D.~P. O'Leary and B.~W. Rust,
\newblock Variable projection for nonlinear least squares problems,
\newblock \emph{Computational Optimization and Applications}, 54 (2013),
  579--593.

\bibitem{Paine1981}
J.~W. Paine, F.~R. de~Hoog and R.~S. Anderssen,
\newblock On the correction of finite difference eigenvalue approximations for
  Sturm--Liouville problems,
\newblock \emph{Computing}, 26 (1981), 123--139.

\bibitem{PallikarakisReview2024}
N.~Pallikarakis,
\newblock A review on the direct and inverse transmission eigenvalue problem
  for the spherically symmetric refractive index,
\newblock \emph{Bolet\'in de la Sociedad Matem\'atica Mexicana}, 30 (2024),
  92.

\bibitem{PallikarakisML2024}
N.~Pallikarakis and A.~Ntargaras,
\newblock Application of machine learning regression models to inverse
  eigenvalue problems,
\newblock \emph{Computers and Mathematics with Applications}, 154 (2024),
  162--174.

\bibitem{PangISPINN2026}
J.~Pang, S.~Shen, G.~Yu and J.~Zhang,
\newblock IS-PINN: A fast and efficient training of physics-informed neural networks using invariant subspace reductions for solving nonlinear diffusion equations,
\newblock \emph{Studies in Applied Mathematics}, 157 (2026), no.~4, e70324.

\bibitem{Parlett1998}
B.~N. Parlett,
\newblock \emph{The Symmetric Eigenvalue Problem},
\newblock Classics in Applied Mathematics 20, SIAM, Philadelphia, 1998.

\bibitem{PoschelTrubowitz1987}
J.~P\"oschel and E.~Trubowitz,
\newblock \emph{Inverse Spectral Theory},
\newblock Academic Press, Boston, 1987.

\bibitem{Rahaman2019}
N.~Rahaman, A.~Baratin, D.~Arpit, F.~Draxler, M.~Lin, F.~Hamprecht, Y.~Bengio
  and A.~Courville,
\newblock On the spectral bias of neural networks,
\newblock in \emph{International Conference on Machine Learning}, 2019.

\bibitem{RaissiPINN2019}
M.~Raissi, P.~Perdikaris and G.~E. Karniadakis,
\newblock Physics-informed neural networks: a deep learning framework for
  solving forward and inverse problems involving nonlinear partial
  differential equations,
\newblock \emph{Journal of Computational Physics}, 378 (2019), 686--707.

\bibitem{Rohrl2005}
N.~R\"ohrl,
\newblock A least-squares functional for solving inverse Sturm--Liouville
  problems,
\newblock \emph{Inverse Problems}, 21 (2005), 2009--2017.

\bibitem{RowanRayleigh2025}
C.~Rowan, A.~Doostan, K.~Maute and J.~Evans,
\newblock Solving engineering eigenvalue problems with neural networks using
  the Rayleigh quotient,
\newblock \emph{International Journal for Numerical Methods in Engineering},
  126 (2025), no.~24, e70209. 


\bibitem{RundellSacks1992}
W.~Rundell and P.~E. Sacks,
\newblock Reconstruction techniques for classical inverse Sturm--Liouville
  problems,
\newblock \emph{Mathematics of Computation}, 58 (1992), no.~197, 161--183.

\bibitem{Straub2025}
C.~Straub, P.~Brendel, V.~Medvedev and A.~Rosskopf,
\newblock Hard-constraining Neumann boundary conditions in physics-informed
  neural networks via Fourier feature embeddings,
\newblock in \emph{ICLR 2025 Workshop on Machine Learning Multiscale
  Processes}, 2025; arXiv:2504.01093.

\bibitem{Tancik2020}
M.~Tancik, P. P.~Srinivasan, B.~Mildenhall, S.~Fridovich-Keil, N.~Raghavan,
  U.~Singhal, R.~Ramamoorthi, J.~T. Barron and R.~Ng,
\newblock Fourier features let networks learn high frequency functions in low
  dimensional domains,
\newblock in \emph{Advances in Neural Information Processing Systems}, 2020.

\bibitem{WangPerdikaris2021}
S.~Wang, Y.~Teng and P.~Perdikaris,
\newblock Understanding and mitigating gradient flow pathologies in
  physics-informed neural networks,
\newblock \emph{SIAM Journal on Scientific Computing}, 43 (2021),
  A3055--A3081.

\bibitem{YangPMNN2023}
Q.~Yang, Y.~Deng, Y.~Yang, Q.~He and S.~Zhang,
\newblock Neural networks based on power method and inverse power method for solving linear eigenvalue problems,
\newblock \emph{Computers and Mathematics with Applications}, 147 (2023),
  14--24.
\newblock Code at \url{https://github.com/yangqh102/PMNN_IPMNN}.

\bibitem{YangDEPINN2023}
Y.~Yang, H.~Gong, S.~Zhang, Q.~Yang, Z.~Chen, Q.~He and Q.~Li,
\newblock A data-enabled physics-informed neural network with comprehensive
  numerical study on solving neutron diffusion eigenvalue problems,
\newblock \emph{Annals of Nuclear Energy}, 183 (2023), 109656.
\newblock Code at \url{https://github.com/YangYuSCU/DE-PINN}.

\bibitem{YinXuMengLiu2024}
W.~Yin, Z.~Xu, P.~Meng, and H.~Liu,
\newblock On a hybrid method for inverse transmission eigenvalue problems,
\newblock \emph{ Annals of Applied Mathematics}, 40 (2024), no.~2, 139--160.


\bibitem{lejeune2022ood}
L.~Yuan, H.~S. Park and E.~Lejeune,
\newblock Towards out-of-distribution generalization for problems in
  mechanics,
\newblock \emph{Computer Methods in Applied Mechanics and Engineering}, 400
  (2022), 115569.

\bibitem{Zettl2005}
A.~Zettl,
\newblock \emph{Sturm--Liouville Theory},
\newblock Mathematical Surveys and Monographs 121, American Mathematical
  Society, Providence, 2005.

\bibitem{ZhangZuZhang2024}
S.~Zhang, J.~Zu and J.~Zhang,
\newblock Deep learning method for finding eigenpairs in Sturm--Liouville
  eigenvalue problems,
\newblock \emph{Electronic Journal of Differential Equations}, 2024 (2024),
  no.~53, 1--17.

\end{thebibliography}
\end{document}